\documentclass[11pt,reqno]{amsart}
\usepackage[T1]{fontenc}
\usepackage{lmodern}
\usepackage[a4paper,textwidth=6.5in,textheight=9in,hcentering]{geometry}
\usepackage{amsmath,amssymb,amsthm,mathtools,mathrsfs}
\usepackage{booktabs,tabularx,array,enumitem,needspace}
\usepackage{xcolor}
\usepackage{etoolbox}
\usepackage{cite}
\usepackage[unicode,hidelinks,bookmarksnumbered]{hyperref}
\hypersetup{
  pdftitle={},
  pdfauthor={Zhiyong Wang and Wei Tang},
  pdfdisplaydoctitle=false
}
\numberwithin{equation}{section}
\def\R{\mathbb R}
\def\Q{\mathbb Q}
\def\C{\mathbb C}
\def\Z{\mathbb Z}
\def\N{\mathbb N}

\theoremstyle{plain}
\newtheorem{theorem}{Theorem}[section]
\newtheorem{lemma}[theorem]{Lemma}
\newtheorem{proposition}[theorem]{Proposition}

\theoremstyle{definition}

\newtheorem{example}[theorem]{Example}
\theoremstyle{remark}
\newtheorem{remark}[theorem]{Remark}

\newif\ifshowrevisions
\showrevisionstrue

\setlist[enumerate,1]{label=\textup{(\roman*)},leftmargin=2.1em,itemsep=3pt,topsep=5pt}
\allowdisplaybreaks[1]
\AfterEndEnvironment{thebibliography}{\enlargethispage{2\baselineskip}}

\title[Integral self-affine measures]{On the non-spectral conjecture for integral self-affine measures}
\author[Z. Wang]{Zhiyong Wang}
\address{School of Mathematics and Statistics, and Hunan Engineering Technology Research Center for Key Technologies and Applications of Smart Education, Hunan First Normal University, Changsha, Hunan 410205, China}
\email{wzyzzql@163.com}
\author[W. Tang]{Wei Tang$^*$}
\address{School of Mathematics and Statistics, and Hunan Engineering Technology Research Center for Key Technologies and Applications of Smart Education, Hunan First Normal University, Changsha, Hunan 410205, China}
\email{twmath2016@163.com}
\thanks{The first author was supported by the Natural Science Foundation of Hunan Province (Grant No. 2024JJ4017) and the Science and Technology Innovation Program of Hunan Province (Grant No. 2024RC3227). The second author was supported by the National Natural Science Foundation of China (Grant No. 12271156), the Natural Science Foundation of Hunan Province (Grant No. 2023JJ40201), the Science and Technology Innovation Program of Hunan Province (Grant No. 2026RC3242) and the Research Development Fund of Hunan First Normal University (Grant No. 2026KYFZ0038). Corresponding author: Wei Tang.}
\date{}

\begin{document}

\begin{abstract}
Let $\mu_{M,D}$ be the equal-weight self-affine probability measure
generated by the maps $x\mapsto M^{-1}(x+d)$, $d\in D$,
where $M\in M_n(\Z)$ is expanding and $D\subset\Z^n$ is finite.
Put $N=\#D\ge2$, $m=|\det M|$, and let $W(m)$ be the additive
semigroup generated by the prime divisors of $m$.
Li's non-spectral conjecture \cite{Li08}
(\textit{J. Funct. Anal.} \textbf{255}, 2008)
asserts that $N\notin W(m)$ implies non-spectrality of $\mu_{M,D}$
and finiteness of every orthogonal exponential family
in $L^2(\mu_{M,D})$.
We prove the non-spectrality assertion in arbitrary dimension
and disprove the finiteness assertion by a planar counterexample.
In fact, $N\notin W(m)$ ensures $\widehat\mu_{M,D}(k)\ne0$
for all $k\in\Z^n$, and we show that this nonvanishing condition
alone forces the closed span of every orthogonal exponential
family to have infinite codimension in $L^2(\mu_{M,D})$.
Under a sharp Hausdorff dimension condition on the mask zero set,
we recover the finiteness assertion by establishing the equivalence
of integer Fourier nonvanishing, the finiteness of every such family,
and the existence of a uniform finite bound on their cardinalities.
Finally, we prove that $\gcd(N,m)=1$ implies non-spectrality
for $2\le N\le6$, and that this range is sharp.
\end{abstract}
\maketitle

\section{Introduction}

Let $\mu$ be a compactly supported Borel probability measure on $\R^n$.
For $\lambda\in\R^n$ and $\Lambda\subset\R^n$, put
\[
 e_\lambda(x)=e^{2\pi i\langle\lambda,x\rangle},\qquad
 E(\Lambda)=\{e_\lambda:\lambda\in\Lambda\}.
\]
We say that $E(\Lambda)$ is orthogonal if $e_\lambda$ and $e_\gamma$ are orthogonal whenever $\lambda,\gamma\in\Lambda$ and $\lambda\ne\gamma$.
We call $\mu$ a \emph{spectral measure} if $E(\Lambda)$ is an orthonormal
basis of $L^2(\mu)$ for some countable set $\Lambda\subset\R^n$.
Such a set $\Lambda$ is called a spectrum of $\mu$.
The existence of exponential bases is a basic problem in harmonic
analysis. For normalized Lebesgue measure it is related to
Fuglede's spectral set problem \cite{Fuglede}. Jorgensen and Pedersen
\cite{JP} showed that singular continuous measures may also be spectral.
Their examples led to extensive studies of the spectral properties
of self-similar and self-affine measures; see
\cite{AnHeLau2015,AnLai2023,DaiFuYan2021,DaiHeLau,DengChen,DengLau2015,%
	DHL,DJ2007a,JKS2011,Li08,Li15,%
	LiMiaoWang2024,Strichartz2000,WangLiu,WangLiuDong2023}
and the references therein.

Let $M\in M_n(\Z)$ be expanding, meaning that all its eigenvalues have
modulus greater than one, and let $D\subset\Z^n$ be finite. Throughout
the paper we assume $N=\#D\ge2$ and write $m=|\det M|$.
The corresponding self-affine measure is the unique probability measure
satisfying \cite{Hutchinson}
\begin{equation}\label{pre:ifs}
 \mu_{M,D}=\frac1N\sum_{d\in D}\mu_{M,D}\circ\phi_d^{-1},
 \qquad \phi_d(x)=M^{-1}(x+d).
\end{equation}
Since $\#D\ge2$, the measure $\mu_{M,D}$ is non-atomic, and hence $L^2(\mu_{M,D})$ is infinite-dimensional.
We denote the transpose of $M$ by $M^*$ and define the mask polynomial and its zero set by
\begin{equation}\label{intro:mask}
 m_D(x)=\frac1N\sum_{d\in D}e^{2\pi i\langle d,x\rangle},
 \qquad Z_D^n=\{x\in[0,1)^n:m_D(x)=0\}.
\end{equation}
We also use $\mathbf0$ and $\mathbf e_j$ for the zero vector and the $j$th standard basis vector in the ambient Euclidean space, respectively, and $I_n$ for the $n\times n$ identity matrix.

If $p_1,\ldots,p_l$ are the distinct prime divisors of $m$, put
\begin{equation*}
 W(m)=\{a_1p_1+\cdots+a_lp_l:a_1,\ldots,a_l\in\Z_{\ge0}\}.
\end{equation*}
Li's non-spectral conjecture \cite{Li08}, in the form stated by Wang
and Liu \cite[Conjecture~1]{WangLiu}, asserts that $N\notin W(m)$
implies that $\mu_{M,D}$ is non-spectral and every orthogonal
exponential family in $L^2(\mu_{M,D})$ is finite.
Wang and Liu \cite[Theorem~1.2]{WangLiu} proved this assertion under
the assumption $Z_D^n\subset\Q^n$.

Following \cite{Li08,WangLiu} (see also \cite{DJ2007a}),
a non-spectral measure $\mu$ is of class~\textup{(I)} if every
orthogonal exponential family in $L^2(\mu)$ is finite, and of
class~\textup{(II)} if there exists an infinite orthogonal
exponential family in $L^2(\mu)$.
The definition of class~\textup{(I)} does not require a uniform bound
on the cardinalities of such families.
We refer to the assertion
\begin{equation}\label{intro:ns}
N\notin W(|\det M|)\quad\Longrightarrow\quad
\mu_{M,D}\text{ is non-spectral}
\end{equation}
as the weak conjecture, and to the assertion
\begin{equation*}
N\notin W(|\det M|)\quad\Longrightarrow\quad
\mu_{M,D}\text{ is non-spectral of class~\textup{(I)}}
\end{equation*}
as the strong conjecture.
The following example disproves the strong conjecture.

\medskip
\noindent\textbf{Counterexample.}
Let
\[
 M=\begin{pmatrix}3&1\\0&3\end{pmatrix},\qquad
 D=\{\mathbf0,\mathbf e_2\},
\]
where $\mathbf0=(0,0)^t$ and $\mathbf e_2=(0,1)^t$.
Then $2\notin W(9)=3\Z_{\ge0}$, but $L^2(\mu_{M,D})$ contains
a countably infinite orthogonal exponential family $E(\Lambda)$.
The measure is nevertheless non-spectral, and hence belongs to
class~\textup{(II)}. Such a set $\Lambda$ is explicitly constructed in
Theorem~\ref{fin:jordan}.

We show, however, that the weak conjecture \eqref{intro:ns}
holds in every dimension. Here and below, we write
$\widehat\mu(\xi)=\int e^{2\pi i\langle\xi,x\rangle}\,d\mu(x)$.
For a closed linear subspace $\mathcal L$ of a Hilbert space
$\mathcal H$, we denote by
\[
\mathcal H\ominus\mathcal L
=\{f\in\mathcal H:\langle f,g\rangle=0
\text{ for all }g\in\mathcal L\}
\]
the orthogonal complement of $\mathcal L$ in $\mathcal H$.
Its dimension is the codimension of $\mathcal L$ in $\mathcal H$.
In fact, we prove the following stronger result.

\begin{theorem}\label{hd:main}
Let $M\in M_n(\Z)$ be expanding, let $D\subset\Z^n$ be finite, and put
$N=\#D\ge2$ and $m=|\det M|$.
\begin{enumerate}[label=\textup{(\roman*)}]
\item If $\widehat\mu_{M,D}(k)\ne0$ for every $k\in\Z^n$, then every
orthogonal exponential family $E(\Lambda)$ in $L^2(\mu_{M,D})$ satisfies
\begin{equation}\label{hd:codim}
\dim\left(L^2(\mu_{M,D})\ominus
\overline{\operatorname{span}}E(\Lambda)\right)=\infty.
\end{equation}
In particular, if $\mu_{M,D}$ is spectral, then
$\widehat\mu_{M,D}(k)=0$ for some $k\in\Z^n\setminus\{0\}$.
\item If $N\notin W(m)$, then
$\widehat\mu_{M,D}(k)\ne0$ for every $k\in\Z^n$.
Consequently, \eqref{hd:codim} holds for every such family,
and hence $\mu_{M,D}$ is non-spectral.	
\end{enumerate}	
\end{theorem}

The proof of part~\textup{(i)} combines an elementary polynomial
argument with finite-dimensional linear algebra and Bessel's inequality.
By choosing bases of suitable spaces of digit vectors, we select
finitely many frequencies that control the whole orthogonal family
at arbitrarily large levels. A uniform estimate on the coding tail
makes the sum of squared coefficients of suitable single-digit
functions with respect to the given orthogonal family arbitrarily small, while the moduli of their inner products with certain pullbacks of
integer-frequency exponentials in the coding space remain bounded
away from zero. Bessel's inequality then rules out finite codimension.	
Part~\textup{(ii)} follows from part~\textup{(i)}, since
the theorem of Lam and Leung \cite{LamLeung} on vanishing
sums of roots of unity implies that $\widehat\mu_{M,D}$
has no integer zeros whenever $N\notin W(m)$
(see Lemma~\ref{pre:zeros}). 
The counterexample above shows that the non-spectrality conclusion
in part~\textup{(ii)} cannot in general be strengthened to
non-spectrality of class~\textup{(I)}.

Under a suitable condition on the Hausdorff dimension of $Z_D^n$,
however, the absence of integer Fourier zeros implies not only
finite orthogonality but also a uniform bound on the cardinalities
of orthogonal exponential families. To state this condition, put
\begin{equation}\label{def:V-r}
V=\operatorname{span}_{\R}\{M^j(d-d'):j\ge0,\ d,d'\in D\},
\qquad r=\dim V.
\end{equation}
We adopt the convention $\dim_H\varnothing=0$.
The following theorem characterizes finite orthogonality
without assuming $N\notin W(m)$.

\begin{theorem}\label{fin:equiv}
Suppose that $\dim_H Z_D^n<n-r+1$.
Then the following statements are equivalent:
\begin{enumerate}[label=\textup{(\roman*)}]
\item Every orthogonal exponential family in $L^2(\mu_{M,D})$ is finite.
\item There exists $K=K(M,D)<\infty$ such that $\#\Lambda\le K$ whenever
$E(\Lambda)$ is orthogonal in $L^2(\mu_{M,D})$.
\item $\widehat\mu_{M,D}(k)\ne0$ for every $k\in\Z^n$.
\end{enumerate}
In particular, if $N\notin W(m)$, then $\mu_{M,D}$ is non-spectral of
class~\textup{(I)}, with a uniform bound on the cardinalities of its
orthogonal exponential families.
\end{theorem}

Wang and Liu \cite[Theorem~1.3 and Remark~3.1]{WangLiu}
showed that $Z_D^n\subset\Q^n$ implies $\#Z_D^n<\infty$,
but not conversely. By Lemma~\ref{pre:mask-dimension},
the finiteness of $Z_D^n$ is equivalent to $\dim_H Z_D^n<1$.
We therefore have
\[
Z_D^n\subset\Q^n \ \Longrightarrow\
\#Z_D^n<\infty
\ \Longleftrightarrow \
\dim_H Z_D^n<1\ \Longrightarrow \
\dim_H Z_D^n<n-r+1.
\]
Neither of the two one-way implications is reversible in general
(see Remark \ref{re:irrational} and
Example~\ref{fin:effective-example}).
Thus Theorem~\ref{fin:equiv} extends the finite orthogonality
criterion of Wang and Liu \cite[Theorem~1.2]{WangLiu}
and also applies to certain infinite mask zero sets. For related results on finite orthogonality and cardinality bounds,
see \cite{Li15,WangLiuDong2023}.
The strict inequality in Theorem~\ref{fin:equiv} cannot in general
be replaced by $\dim_H Z_D^n\le n-r+1$.
Indeed, Example~\ref{fin:same-matrix} gives, for the same planar
matrix, two non-collinear eight-element digit sets satisfying
$N\notin W(m)$ and $\dim_H Z_D^2=1$, whose associated measures
belong to classes~\textup{(I)} and \textup{(II)}, respectively.

The condition $\gcd(N,m)=1$ is strictly weaker than
$N\notin W(m)$. For instance, $\gcd(5,6)=1$,
whereas $5=2+3\in W(6)$.
The following theorem shows that coprimality alone implies
non-spectrality for small digit sets and that the bound on
the number of digits is sharp.

\begin{theorem}\label{intro:coprimality}
Let $M\in M_n(\Z)$ be expanding, let $D\subset\Z^n$ be finite,
and put $N=\#D\ge2$ and $m=|\det M|$.
\begin{enumerate}[label=\textup{(\roman*)}]
	\item If $2\le N\le6$ and $\gcd(N,m)=1$, then
	$\mu_{M,D}$ is non-spectral.
	\item For $M=6I_6$ and
	$D=\{\mathbf0,\mathbf e_1,\ldots,\mathbf e_6\}$,
	where $\mathbf e_1,\ldots,\mathbf e_6$ are the standard basis
	vectors of $\R^6$, the measure $\mu_{M,D}$ is spectral,
	although $\gcd(N,m)=1$.
\end{enumerate}	
\end{theorem}

Under the coprimality assumption in part~\textup{(i)},
the only case not covered by Theorem~\ref{hd:main}\textup{(ii)}
is $N=5$ and $6\mid m$.
For five digits, Proposition~\ref{fin:digit-orbit-five}
gives a stronger non-spectrality criterion in terms of the
determinant of $M$ on the invariant subspace generated
by a single digit difference.
Its proof combines Deng and Chen's theorem \cite{DengChen},
a lemma on squaring the phase factors at a single digit position,
and the finite frequency selection and tail estimates developed in
Section~\ref{sec:integer}.
The example in part~\textup{(ii)} is constructed from the matrix $P_7$
in \cite[\S5.7.2, (96)]{TadejZyczkowski}. We give an explicit spectrum
and prove its completeness directly.
Thus seven is the smallest number of digits for which
a spectral integral self-affine measure can satisfy
$\gcd(N,m)=1$.

The rest of the paper is organized as follows.
Section~\ref{pre:section} presents some preliminary results.
Section~\ref{sec:integer} is devoted to the proof of
Theorem~\ref{hd:main}.
In Section~\ref{sec:conjecture}, we prove Theorem~\ref{fin:equiv}
and construct examples of both non-spectral classes.
Finally, Section~\ref{sec:coprimality} establishes
Theorem~\ref{intro:coprimality}.

\section{Preliminaries}\label{pre:section}

We collect the Fourier, geometric and coding facts used below. 
All complex inner products are linear in the first variable.
For a linear operator $T$ between Hilbert spaces, $T^*$
denotes its adjoint.
Throughout, $\N=\{1,2,\ldots\}$,
$\mathcal Z(f)=\{x:f(x)=0\}$, and $e(t)=e^{2\pi it}$ for $t\in \R$.
We use the Euclidean norm and its induced matrix norm, and write
$\|x\|_\infty=\max_j|x_j|$ for vectors.

\subsection{Fourier transforms and zeros at integer points}

For a Borel probability measure $\nu$ on $\R^n$, we use
\[
\langle f,g\rangle_{L^2(\nu)}
=\int f\overline g\,d\nu.
\]
Let $A=M^*$. For a nonempty finite set $S$, write
$\delta_S=(\#S)^{-1}\sum_{s\in S}\delta_s$, where $\delta_s$ is the Dirac measure at $s$.
By \eqref{pre:ifs},
\begin{equation}\label{pre:product}
\mu_{M,D}
=\mathop{\ast}_{j=1}^{\infty}\delta_{M^{-j}D},
\qquad
\widehat\mu_{M,D}(\xi)
=\prod_{j=1}^{\infty}m_D(A^{-j}\xi),
\end{equation}
where $m_D=\widehat{\delta_D}$ is given by
\eqref{intro:mask}. Since
$\langle e_\lambda,e_\gamma\rangle_{L^2(\nu)}
=\widehat\nu(\lambda-\gamma)$, we have
\begin{equation}\label{pre:orth}
E(\Lambda)\text{ is orthogonal in }L^2(\nu)
\quad\Longleftrightarrow\quad
(\Lambda-\Lambda)\setminus\{0\}
\subset\mathcal Z(\widehat\nu).
\end{equation}
Replacing $\Lambda$ by $\Lambda-\lambda_0$, where
$\lambda_0\in\Lambda$, preserves both orthogonality and
completeness. Thus, when $\Lambda\ne\varnothing$, we may assume $0\in\Lambda$.
For an orthogonal family $E(\Lambda)$, Bessel's inequality gives
\[
\sum_{\lambda\in\Lambda}
|\langle f,e_\lambda\rangle_{L^2(\nu)}|^2
\le \|f\|_{L^2(\nu)}^2,
\qquad f\in L^2(\nu),
\]
with equality for every $f\in L^2(\nu)$ when
$\Lambda$ is a spectrum.

\begin{lemma}\label{pre:zeros}
For the measure $\mu_{M,D}$ in \eqref{pre:ifs}, we have
\begin{equation}\label{pre:layers}
\mathcal Z(\widehat\mu_{M,D})
=\bigcup_{j\ge1}A^j\mathcal Z(m_D), \qquad A=M^*.
\end{equation}
If $N\notin W(m)$, where $m=|\det M|$, then
\begin{equation*}
m_D(x)\ne0\quad(x\in\Z[1/m]^n),
\qquad
\widehat\mu_{M,D}(k)\ne0\quad(k\in\Z^n),
\end{equation*}
where $\Z[1/m]=\{a/m^h:a\in\Z,\ h\ge0\}$.	
\end{lemma}

\begin{proof}
Since $A$ is expanding and $|1-m_D(t)|\le C\|t\|$
for some $C>0$, we have
\[
\sum_{j=1}^{\infty}|1-m_D(A^{-j}\xi)|
\le C\sum_{j=1}^{\infty}\|A^{-j}\xi\|<\infty
\qquad(\xi\in\R^n).
\]
Hence the product in \eqref{pre:product} vanishes if and
only if one of its factors vanishes. This proves
\eqref{pre:layers}.

Now assume $N\notin W(m)$. For $x\in\Z[1/m]^n$,
choose $h\ge1$ such that $m^hx\in\Z^n$.
For each $d\in D$,
\[
\left(e^{2\pi i\langle d,x\rangle}\right)^{m^h}
=e^{2\pi i\langle d,m^hx\rangle}=1.
\]
If $m_D(x)=0$, then
$
\sum_{d\in D}e^{2\pi i\langle d,x\rangle}=0,
$
where each summand is an $m^h$-th root of unity.
The theorem of Lam and Leung \cite{LamLeung} then gives
$N\in W(m^h)=W(m)$, contrary to $N\notin W(m)$.
Thus $m_D(x)\ne0$ for every $x\in\Z[1/m]^n$. Finally, by the adjugate formula, $A^{-j}k\in m^{-j}\Z^n$ for every
$k\in\Z^n$ and $j\ge1$. Therefore
$m_D(A^{-j}k)\ne0$, and \eqref{pre:layers} gives
$\widehat\mu_{M,D}(k)\ne0$.	
\end{proof}

In particular, if $N\notin W(m)$ and $E(\Lambda)$ is
orthogonal in $L^2(\mu_{M,D})$, then distinct points of
$\Lambda$ cannot differ by an integer vector.

\begin{proposition}\label{pre:integer-orbit}
The Fourier transform $\widehat\mu_{M,D}$ has an integer zero if and only
if there exists an infinite orthogonal exponential family with frequencies
in $\Z^n$.
\end{proposition}

\begin{proof}
The necessity of an integer zero for such a family follows from
\eqref{pre:orth}. Conversely, suppose $\widehat\mu_{M,D}(k)=0$ for
some $k\in\Z^n\setminus\{0\}$. By \eqref{pre:layers}, there exists
$h\ge1$ such that $m_D(A^{-h}k)=0$. Set
$\Lambda=\{\lambda_i=A^{hi}k:i\ge0\}$. Since $A$ is expanding,
\[
 \|\lambda_i\|\ge\frac{\|k\|}{\|A^{-hi}\|}\longrightarrow\infty
 \qquad(i\to\infty).
\]
Hence $\Lambda$ is an infinite subset of $\Z^n$. For $j>i\ge0$,
\begin{equation*}
 A^{-h(i+1)}(\lambda_i-\lambda_j)=A^{-h}k-A^{h(j-i-1)}k.
\end{equation*}
Since $A^{h(j-i-1)}k\in\Z^n$, periodicity gives
$m_D(A^{-h(i+1)}(\lambda_i-\lambda_j))=m_D(A^{-h}k)=0$.
By \eqref{pre:layers} and \eqref{pre:orth}, using the symmetry of $\mathcal Z(\widehat\mu_{M,D})$
(which follows from $\widehat\mu_{M,D}(-\xi)=\overline{\widehat\mu_{M,D}(\xi)}$), $E(\Lambda)$ is orthogonal.
\end{proof}

\subsection{The mask zero set and its dimension}

\begin{lemma}\label{pre:mask-dimension}
Let $V$ and $r$ be as defined in \eqref{def:V-r}.
Then the following statements hold.
\begin{enumerate}[label=\textup{(\roman*)}]
\item $\dim_H Z_D^n\in\{0,\ldots,n-1\}$, and
\begin{equation}\label{pre:zerodimension}
\dim_H Z_D^n<1
\quad\Longleftrightarrow\quad
\dim_H Z_D^n=0
\quad\Longleftrightarrow\quad
\#Z_D^n<\infty.
\end{equation}

\item The zero set of $m_D$ satisfies
\begin{equation}\label{pre:zerosplit}
\mathcal Z(m_D)=\bigl(\mathcal Z(m_D)\cap V\bigr)+V^\perp.
\end{equation}
Moreover, if $Z_D^n\ne\varnothing$, then
\begin{equation}\label{pre:maskdimension}
\dim_H Z_D^n
=\dim_H\bigl(\mathcal Z(m_D)\cap V\bigr)+n-r.
\end{equation}

\item The inequality $\dim_H Z_D^n<n-r+1$ holds if and only
if there exists a finite set $F\subset V$ such that
\begin{equation}\label{pre:finite-representatives}
\mathcal Z(m_D)=F+\Z^n+V^\perp.
\end{equation}	
\end{enumerate}	
\end{lemma}

\begin{proof}
\emph{\textup{(i)}.}
If $Z_D^n=\varnothing$, the assertions follow immediately from
our convention $\dim_H\varnothing=0$. Assume henceforth that
$Z_D^n\ne\varnothing$. For $x=(x_1,\ldots,x_n)\in\R^n$, put $z(x)=(e^{2\pi ix_1},\ldots,e^{2\pi ix_n})$ and
$z^d=\prod_{\ell=1}^n z_\ell^{d_\ell}$. The image of $Z_D^n$
under $z$ is
\[
S=\left\{z\in\C^n:|z_\ell|=1\ (1\le\ell\le n),\
\sum_{d\in D}z^d=0\right\}.
\]
Writing $z_\ell=a_\ell+ib_\ell$, we have
$a_\ell^2+b_\ell^2=1$ and
$z_\ell^{-1}=\overline{z_\ell}=a_\ell-ib_\ell$ on the unit
circle. Thus the real and imaginary parts of
$\sum_{d\in D}z^d$ can be expressed as real polynomials in
$a_1,b_1,\ldots,a_n,b_n$. Hence $S$ is a real algebraic set
in $\R^{2n}$ and, in particular, a semialgebraic set.
By the semialgebraic decomposition theorem
\cite[Theorem~1.3]{Coste}, $S$ is a finite disjoint union
of connected real analytic manifolds $S_1,\ldots,S_k$.

We next show that $\dim_H Z_D^n=\dim_H S$.
For $x,y\in\R^n$ with $\|x-y\|_\infty\le1/2$, we have
\[
\|z(x)-z(y)\|^2
=4\sum_{\ell=1}^n\sin^2\bigl(\pi(x_\ell-y_\ell)\bigr).
\]
Using $2|t|/\pi\le|\sin t|\le|t|$ for $|t|\le\pi/2$,
we obtain
$
4\|x-y\|\le\|z(x)-z(y)\|\le2\pi\|x-y\|.
$
Thus $z$ is bi-Lipschitz on each of the $2^n$ half-open
subcubes of side length $1/2$ forming $[0,1)^n$.
Since Hausdorff dimension is invariant under bi-Lipschitz
maps and is finitely stable, we have
$\dim_H Z_D^n=\dim_H S$.
Let $d_j$ be the dimension of $S_j$.
Since the Hausdorff dimension of a smooth manifold equals
its usual dimension, we obtain
\[
\dim_H Z_D^n=\dim_H S
=\max_{1\le j\le k}\dim_H S_j
=\max_{1\le j\le k}d_j.
\]
Each $S_j$ is contained in the $n$-dimensional manifold
$(\mathbb S^1)^n$, so $d_j\le n$. If $d_j=n$ for some $j$,
then $S_j$ contains a nonempty open subset of
$(\mathbb S^1)^n$. This would imply that $m_D$ vanishes
on a nonempty open subset of $\R^n$ and hence identically
by analyticity, contrary to $m_D(0)=1$. Thus
\[
\dim_H Z_D^n\in\{0,\ldots,n-1\}.
\]
In particular, $\dim_H Z_D^n<1$ if and only if
$\dim_H Z_D^n=0$. If $\dim_H Z_D^n=0$, then $\dim_H S=0$, and hence
$d_j=0$ for every $1\le j\le k$. Since every point of a
zero-dimensional manifold is isolated and each $S_j$ is
connected, each $S_j$ consists of a single point. 
As $z$ is one-to-one on $[0,1)^n$, we have
$\#Z_D^n=\#S=k<\infty$. Conversely, every finite set has
Hausdorff dimension zero under our convention. This proves
\eqref{pre:zerodimension}.

\smallskip
\emph{\textup{(ii)}.}
Recall that $V$ and $r$ are defined in \eqref{def:V-r}.
Fix $d_0\in D$. Since $d-d_0\in V$ for every $d\in D$,
we have $\langle d-d_0,w\rangle=0$ for every $w\in V^\perp$.
Hence, for $u\in V$ and $w\in V^\perp$,
\[
m_D(u+w)
=\frac1N\sum_{d\in D}
e^{2\pi i\langle d,u\rangle}e^{2\pi i\langle d,w\rangle}
=e^{2\pi i\langle d_0,w\rangle}m_D(u).
\]
Consequently, $m_D(u+w)=0$ if and only if $m_D(u)=0$.
Since $\R^n=V\oplus V^\perp$, this gives
\eqref{pre:zerosplit}.

Suppose that $Z_D^n\ne\varnothing$.
By the orthogonality of $V$ and $V^\perp$, the map
$(u,w)\mapsto u+w$ is an isometry from
$(\mathcal Z(m_D)\cap V)\times V^\perp$ onto
$\mathcal Z(m_D)$.
Since $\dim V^\perp=n-r$, the product formula for
Hausdorff dimension with a Euclidean space gives
\[
\begin{aligned}
\dim_H\mathcal Z(m_D)
=\dim_H\bigl((\mathcal Z(m_D)\cap V)\times V^\perp\bigr)
=\dim_H\bigl(\mathcal Z(m_D)\cap V\bigr)+n-r.
\end{aligned}
\]
Since $\mathcal Z(m_D)=Z_D^n+\Z^n$, the countable stability
of Hausdorff dimension gives
$\dim_H\mathcal Z(m_D)=\dim_H Z_D^n$.
This proves \eqref{pre:maskdimension}.

\smallskip
\emph{\textup{(iii)}.}
If $Z_D^n=\varnothing$, both conditions hold with
$F=\varnothing$. We therefore assume $Z_D^n\ne\varnothing$. Since $V$ is spanned by the integer vectors $M^j(d-d')$,
we may choose a real basis $v_1,\ldots,v_r$ of $V$ from
these vectors. Let $Q=(v_1,\ldots,v_r)$ and put
\[
g(t)=m_D(Qt)=\frac1N\sum_{d\in D}
e^{2\pi i\langle Q^*d,t\rangle},
\qquad Z_g=\mathcal Z(g)\cap[0,1)^r.
\]
Since $Q^*d\in\Z^r$ for every $d\in D$, $g$ is a
$\Z^r$-periodic trigonometric polynomial with $g(0)=1$.
Thus the argument in part~\textup{(i)} also applies to $Z_g$. By the choice of the columns of $Q$, the linear map
$Q:\R^r\to V$ is an isomorphism and hence bi-Lipschitz.
Moreover, since $g(t)=m_D(Qt)$, we have
$
\mathcal Z(m_D)\cap V
=Q\mathcal Z(g)=Q(Z_g+\Z^r).
$
It follows from the bi-Lipschitz invariance and countable stability
of Hausdorff dimension that
$
\dim_H\bigl(\mathcal Z(m_D)\cap V\bigr)
=\dim_H\mathcal Z(g)=\dim_H Z_g.
$
Together with \eqref{pre:maskdimension}, this gives
\[
\dim_H Z_D^n=\dim_H Z_g+n-r.
\]

Suppose that $\dim_H Z_D^n<n-r+1$. Then $\dim_H Z_g<1$,
so $Z_g$ is finite by the argument in part~\textup{(i)}.
Put $F=QZ_g$. Then $F$ is a finite subset of
$\mathcal Z(m_D)\cap V$. By \eqref{pre:zerosplit},
\[
\mathcal Z(m_D)
=Q\mathcal Z(g)+V^\perp
=F+Q\Z^r+V^\perp
\subset F+\Z^n+V^\perp,
\]
where the last inclusion follows from the fact that $Q$
has integer entries. Conversely, for any $f\in F$, $z\in\Z^n$ and
$w\in V^\perp$, the periodicity of $m_D$ and
\eqref{pre:zerosplit} give
$
m_D(f+z+w)=m_D(f+w)=0.
$
Hence $F+\Z^n+V^\perp\subset\mathcal Z(m_D)$.
This proves \eqref{pre:finite-representatives}.

For the reverse implication, suppose that
\eqref{pre:finite-representatives} holds for some
finite set $F\subset V$. Then
\[
\mathcal Z(m_D)
=\bigcup_{f\in F}\bigcup_{z\in\Z^n}(f+z+V^\perp).
\]
Since each $f+z+V^\perp$ is an affine subspace of
dimension $n-r$, the countable stability of Hausdorff
dimension yields
$
\dim_H Z_D^n=\dim_H\mathcal Z(m_D)
=n-r<n-r+1.
$
This completes the proof.
\end{proof}

\subsection{The coding space}
Let $\Omega=D^{\N}$ be equipped with the product probability
measure $\mathbb P=\bigotimes_{j\ge1}\delta_D$.
Thus the coordinates $\omega_j$ of
$\omega=(\omega_1,\omega_2,\ldots)\in\Omega$ are independent
and uniformly distributed on $D$.
Define the coding map $\pi:\Omega\to\R^n$ by
\begin{equation}\label{pre:code}
\pi(\omega)=\sum_{j\ge1}M^{-j}\omega_j.
\end{equation}
Since $D$ is finite and $\sum_{j\ge1}\|M^{-j}\|<\infty$,
the series converges uniformly on $\Omega$.
Let $\pi_*\mathbb P$ denote the pushforward of $\mathbb P$ under $\pi$.
By independence of the digits and \eqref{pre:product}, {we have}
$
\pi_*\mathbb P
=\mathop{\ast}_{j=1}^{\infty}\delta_{M^{-j}D}
=\mu_{M,D}.
$
Define
\[
U:L^2(\mu_{M,D})\longrightarrow L^2(\Omega,\mathbb P),
\qquad Uf=f\circ\pi.
\]
Since $\pi_*\mathbb P=\mu_{M,D}$, we have
$
\|Uf\|_{L^2(\mathbb P)}^2
=\int_\Omega|f(\pi(\omega))|^2\,d\mathbb P(\omega)
=\|f\|_{L^2(\mu_{M,D})}^2.
$
Hence $U$ is a well-defined linear isometry. Denote its range by
$\mathcal H=U(L^2(\mu_{M,D}))$, which is a closed
subspace of $L^2(\Omega,\mathbb P)$.

On the space of complex-valued functions on $D$, we use
the inner product
\[
\langle v,w\rangle_D
=\frac1N\sum_{d\in D}v(d)\overline{w(d)},
\qquad \|v\|_D^2=\langle v,v\rangle_D.
\]
For $\lambda\in\R^n$ and $h\ge1$, put
$
u_{\lambda,h}(d)=e^{2\pi i\langle d,A^{-h}\lambda\rangle}
\;(d\in D) 
$
and 
$
F_\lambda=Ue_\lambda.
$
Since $A=M^*$, it follows from \eqref{pre:code} that
\begin{equation}\label{hd:rows}
F_\lambda(\omega)
=e^{2\pi i\langle\lambda,\pi(\omega)\rangle}
=\prod_{j\ge1}u_{\lambda,j}(\omega_j).
\end{equation}
Moreover, $\|u_{\lambda,h}\|_D=1$, and
\begin{equation}\label{hd:rowinner}
\begin{aligned}
\langle u_{\lambda,h},u_{\gamma,h}\rangle_D
=\frac1N\sum_{d\in D}
e^{2\pi i\langle d,A^{-h}(\lambda-\gamma)\rangle}
=m_D(A^{-h}(\lambda-\gamma)).
\end{aligned}
\end{equation}
In particular, the isometry $U$ maps any orthogonal
exponential family $E(\Lambda)$ in $L^2(\mu_{M,D})$
to an orthonormal family $\{F_\lambda:\lambda\in\Lambda\}$
in $L^2(\Omega,\mathbb P)$.

\section{Integer Fourier zeros and non-spectrality}\label{sec:integer}

Write $\mu=\mu_{M,D}$ and retain the notation of the
coding space introduced above. For functions on $\Omega$,
we omit the subscript $L^2(\Omega,\mathbb P)$ from inner
products and norms here and below.

\subsection{An elementary polynomial lemma and finite frequency selection}

A trigonometric polynomial with integer frequencies on $\R^q$ is a finite sum
\[
 P(x)=\sum_{k\in F}c_k e(\langle k,x\rangle)=\sum_{k\in F}c_k e^{2\pi i\langle k,x\rangle},
 \qquad F\subset\Z^q\text{ finite},\quad c_k\in\C.
\]

\begin{lemma}\label{hd:poly}
Let $q\in\N$. There do not exist sequences of points
$(x_j)_{j\ge1}$ in $\R^q$ and trigonometric polynomials
$(P_j)_{j\ge1}$ with integer frequencies such that
\[
 P_i(x_i)\ne0,\qquad P_i(x_j)=0\quad(j>i).
\]
\end{lemma}

\begin{proof}
Suppose that such sequences exist. For
$x=(t_1,\ldots,t_q)\in\R^q$, put
$z=z(x)=(e(t_1),\ldots,e(t_q))$. Write
\[
P_j(x)=\sum_{k\in F_j}c_{j,k}e(\langle k,x\rangle)
=\sum_{k\in F_j}c_{j,k}z^k,
\qquad z^k=\prod_{\ell=1}^qz_\ell^{k_\ell}.
\]
Since $F_j$ is finite, we can choose
$\beta_j\in\Z_{\ge0}^q$ such that
$k+\beta_j\in\Z_{\ge0}^q$ for every $k\in F_j$.
Then
$
\widetilde P_j(z)
=\sum_{k\in F_j}c_{j,k}z^{k+\beta_j}
=z^{\beta_j}P_j(x)
$
is an ordinary polynomial. Putting $w_j=z(x_j)$ and noting
that every coordinate of $w_j$ is nonzero, we obtain
$
\widetilde P_j(w_j)\ne0$ and $\widetilde P_j(w_\ell)=0$ for $\ell>j$.
For $\alpha\in\Z_{\ge0}^q$, write
$|\alpha|=\sum_{\ell=1}^q\alpha_\ell$.
Order monomials first by total degree and then lexicographically:
$z^\alpha\prec z^\beta$ if $|\alpha|<|\beta|$, or if
$|\alpha|=|\beta|$ and $\alpha_\ell<\beta_\ell$ at the first
coordinate $\ell$ where they differ.
Every nonempty set of monomials has a least element in this order,
since it has a least total degree and there are only finitely many
monomials of that degree.
Moreover, multiplication by a common monomial preserves the order:
if $z^\alpha\prec z^\beta$, then
$z^{\alpha+\gamma}\prec z^{\beta+\gamma}$ for every
$\gamma\in\Z_{\ge0}^q$.

For each $j$, among all polynomials $G$ satisfying
$G(w_j)\ne0$ and $G(w_\ell)=0$ $(\ell>j)$,
choose one, denoted by $G_j$, with the smallest leading
monomial (the largest monomial with a nonzero coefficient).
Such a choice is possible since $\widetilde P_j$ satisfies
these conditions and every nonempty set of monomials has
a least element.
Dividing $G_j$ by its leading coefficient, we may write
\[
G_j(z)=z^{\alpha_j}+R_j(z),
\qquad \alpha_j\in\Z_{\ge0}^q,
\]
where every monomial in $R_j$ is smaller than $z^{\alpha_j}$.

Suppose that $i<j$ and $\alpha_i\le\alpha_j$ coordinatewise.
Since $\alpha_j-\alpha_i\in\Z_{\ge0}^q$, we may form
the polynomial
\[
\begin{aligned}
Q(z)
=G_j(z)-z^{\alpha_j-\alpha_i}G_i(z)
=R_j(z)-z^{\alpha_j-\alpha_i}R_i(z).
\end{aligned}
\]
As multiplication by a common monomial preserves the order,
every monomial in $Q$ is smaller than $z^{\alpha_j}$.
Since $i<j$, we have $G_i(w_\ell)=0$ for every $\ell\ge j$.
Consequently,
\[
Q(w_j)=G_j(w_j)\ne0,\qquad
Q(w_\ell)=G_j(w_\ell)=0\quad(\ell>j).
\]
Thus $Q$ satisfies the defining conditions for $G_j$ but has
a smaller leading monomial, contrary to the choice of $G_j$.

On the other hand, every sequence of nonnegative integers has
an infinite nondecreasing subsequence. Indeed, either some value
occurs infinitely often, or only finitely many terms lie below
any fixed bound, in which case we can choose a strictly
increasing subsequence.
Writing $\alpha_j=(\alpha_{j,1},\ldots,\alpha_{j,q})$,
we apply this fact successively to the $q$ coordinates,
each time passing to an infinite subsequence of the preceding one.
We thus obtain indices $j_1<j_2<\cdots$ such that
$\alpha_{j_1,\ell}\le\alpha_{j_2,\ell}\le\cdots
, 1\le\ell\le q$.
In particular, $j_1<j_2$ and
$\alpha_{j_1}\le\alpha_{j_2}$ coordinatewise,
a contradiction.	
\end{proof}

We now apply Lemma~\ref{hd:poly} to the digit vectors.
Fix $\gamma_1,\ldots,\gamma_q\in\R^n$, put
$x_h=(A^{-h}\gamma_1,\ldots,A^{-h}\gamma_q)$ for $h\ge0$,
and let $B=\operatorname{diag}(A,\ldots,A)$.
Then $B^ix_h=x_{h-i}$ whenever $h\ge i\ge0$.
If a trigonometric polynomial $P$ with integer frequencies
on $\R^{nq}$ satisfies $P(x_b)\ne0$ at some level $b\ge1$,
then $P(x_h)\ne0$ for arbitrarily large $h$.
Otherwise, let $b_0$ be the last level at which
$P(x_{b_0})\ne0$. For $i\ge1$, put $y_i=x_{b_0+i}$ and
$P_i(x)=P(B^ix)$. Since $B$ has integer entries and
$e(\langle k,B^ix\rangle)=e(\langle(B^*)^ik,x\rangle)$,
each $P_i$ is a trigonometric polynomial with integer
frequencies. Moreover,
\[
P_i(y_i)=P(x_{b_0})\ne0,\qquad
P_i(y_j)=P(x_{b_0+j-i})=0\quad(j>i),
\]
contrary to Lemma~\ref{hd:poly}.

We will use the following consequence: if finitely many fixed
families of digit vectors are each linearly independent at a
common level $b\ge1$, then they are each linearly independent at
arbitrarily large common levels $h$.
Indeed, for fixed frequencies $\gamma_1,\ldots,\gamma_{s}$,
the vectors $u_{\gamma_1,h},\ldots,u_{\gamma_{s},h}$ are
linearly independent if and only if their Gram determinant
\[
\det\bigl[\langle u_{\gamma_i,h},u_{\gamma_j,h}\rangle_D\bigr]_{i,j=1}^{s}
=\det\bigl[m_D(A^{-h}(\gamma_i-\gamma_j))\bigr]_{i,j=1}^{s}
\]
is nonzero, where the equality follows from
\eqref{hd:rowinner}.
Since $D\subset\Z^n$, each $m_D(t_i-t_j)$, with $t_i,t_j\in\R^n$, is a trigonometric
polynomial with integer frequencies in the variables $t_i,t_j$.
Taking all the distinct frequencies involved as the list
$\gamma_1,\ldots,\gamma_q$ above, the product of the Gram determinants
is the value at $x_h$ of such a polynomial.
The hypothesis makes this polynomial nonzero at $x_b$, and the
preceding observation gives the assertion.

\begin{lemma}\label{hd:selection}
Let $\Lambda\subset\R^n$, and for each $\gamma\in\Lambda$ let $P_\gamma$
be a trigonometric polynomial with integer frequencies on $\R^n$ such that
$P_\gamma(\gamma)\ne0$. Then there exist a finite set $\Gamma\subset\Lambda$
and arbitrarily large integers $h$ such that, for every $\lambda\in\Lambda$,
there is a $\gamma\in\Gamma$ satisfying
\begin{equation}\label{hd:cover}
 P_\gamma(\lambda)\ne0,\qquad
 \langle u_{\lambda,h},u_{\gamma,h}\rangle_D\ne0.
\end{equation}
\end{lemma}

\begin{proof}
Start with $X=\Lambda$, $S=\N$ and $\Gamma=\varnothing$.
Here $X$ consists of the points still to be covered,
$\Gamma$ is the set of frequencies already selected, and
$S$ consists exactly of the levels at which each previously
selected family of vectors remains linearly independent.
Throughout the construction, we keep $S$ unbounded and ensure
that \eqref{hd:cover} holds for every $x\in\Lambda\setminus X$
and every $h\in S$ with some $\gamma\in\Gamma$.

If $X\ne\varnothing$, for $x\in X$ and $h\in S$ put
\[
V_h(x)=\operatorname{span}
\{u_{\gamma,h}:\gamma\in X,\ P_\gamma(x)\ne0\}.
\]
Since $P_x(x)\ne0$ and $\|u_{x,h}\|_D=1$, we have
$0\ne u_{x,h}\in V_h(x)$.
As the space of functions on $D$ has dimension $N$,
we have $1\le\dim V_h(x)\le N$.
Thus the maximum
\[
s=\max_{x\in X,\ h\in S}\dim V_h(x)
\]
is attained at some $x_0\in X$ and $b\in S$.
Choose a basis $u_{\gamma_1,b},\ldots,u_{\gamma_{s},b}$
of $V_b(x_0)$ from the vectors defining this space.
In particular, $\gamma_i\in X$ and $P_{\gamma_i}(x_0)\ne0$
for every $1\le i\le s$. Put
\[
P(x)=\prod_{i=1}^{s}P_{\gamma_i}(x),
\qquad
S'=\{h\in S:u_{\gamma_1,h},\ldots,u_{\gamma_{s},h}
\text{ are linearly independent}\}.
\]
Then $P(x_0)\ne0$ and $b\in S'$.
Since $S'$ consists exactly of the levels satisfying all the
linear independence requirements accumulated so far,
the preceding observation shows that $S'$ is unbounded.

For $x\in X$ with $P(x)\ne0$ and $h\in S'$, we have
$P_{\gamma_i}(x)\ne0$ for every $i$, so the selected vectors
belong to $V_h(x)$. By the definition of $S'$ and the
maximality of $s$,
\[
s=\dim\operatorname{span}
\{u_{\gamma_1,h},\ldots,u_{\gamma_{s},h}\}
\le\dim V_h(x)\le s.
\]
Hence these vectors form a basis of $V_h(x)$.
Since $0\ne u_{x,h}\in V_h(x)$, it cannot be orthogonal
to all these basis vectors, for otherwise it would be
orthogonal to itself.
Thus \eqref{hd:cover} holds for $x$ with one of the
frequencies $\gamma_1,\ldots,\gamma_{s}$.
Replace $(\Gamma,S,X)$ by
$
\bigl(\Gamma\cup\{\gamma_1,\ldots,\gamma_{s}\},
\ S',\ X\cap\mathcal Z(P)\bigr)
$.
Since $P(x_0)\ne0$, at least one point is removed from $X$.
The newly removed points are covered at every level in $S'$,
while the previously covered points remain covered because
$\Gamma$ is enlarged and $S$ is restricted.

Repeat the construction while $X$ is nonempty.
If it never terminates, let $X_i$, $P_i$ and $x_i$ be
the set before step $i$, the polynomial chosen there
and the corresponding point $x_0$, respectively.
Each $P_i$ is a trigonometric polynomial with integer frequencies.
Then $P_i(x_i)\ne0$ and
$X_{i+1}=X_i\cap\mathcal Z(P_i)$.
For $j>i$, we have $x_j\in X_j\subseteq X_{i+1}$, so
$P_i(x_j)=0$, contrary to Lemma~\ref{hd:poly}.
Thus the construction terminates with $X=\varnothing$,
$\Gamma$ finite and $S$ unbounded.
This proves the lemma.		
\end{proof}

\subsection{Testing an orthogonal family on one digit}

\begin{lemma}\label{hd:weights}
Let $E(\Lambda)$ be orthogonal in $L^2(\mu)$.
{Suppose that $P$ is a trigonometric polynomial with integer frequencies
such that
\begin{equation}\label{hd:detect}
 \mathcal Z(P)\subset\mathcal Z(m_D),\qquad
 (\Lambda-\Lambda)\setminus\{0\}\subset
 \bigcup_{\ell\ge1} A^\ell\mathcal Z(P),
\end{equation}
and
\begin{equation}\label{hd:detect-integer}
 P(A^{-\ell}k)\ne0\qquad(k\in\Z^n,\ \ell\ge1).
\end{equation}}
If $g:D\to\C$ satisfies
$\frac1N\sum_{d\in D}g(d)=0$ and $\|g\|_D=1$,
then, for $\psi_h(\omega)=g(\omega_h)$,
\begin{equation}\label{hd:liminf}
 \liminf_{h\to\infty}\sum_{\lambda\in\Lambda}
       |\langle\psi_h,F_\lambda\rangle|^2=0.
\end{equation}
\end{lemma}

\begin{proof}
The assertion is immediate if $\Lambda=\varnothing$.
Assume that $\Lambda$ is nonempty.
We first construct a trigonometric polynomial with integer
frequencies that detects the zeros of $P$ at the first $H$ levels.
For each integer $H\ge1$, put $q_H=m^H$, $F_{q_H}=\{0,1,\ldots,q_H-1\}^n$, and
\[
Q_H(x)=\prod_{a\in F_{q_H}}\prod_{\ell=1}^H
P(A^{-\ell}(x+a)).
\]
The adjugate formula gives $q_HA^{-\ell}\in M_n(\Z)$ for
$1\le\ell\le H$. Thus $Q_H$ is a trigonometric polynomial
with frequencies in $q_H^{-1}\Z^n$. It is also $\Z^n$-periodic:
adding an integer vector to $x$ permutes the residues
$a$ modulo $q_H\Z^n$, and replacing $a$ by $a+q_Hz$ with
$z\in\Z^n$ leaves every factor unchanged.
Averaging its trigonometric expansion over $x+a$,
$a\in F_{q_H}$, therefore leaves $Q_H$ unchanged.
For $k\in\Z^n$, the identity
\[
\frac1{q_H^n}\sum_{a\in F_{q_H}}e(\langle k,a\rangle/q_H)
=\begin{cases}
1,&k\in q_H\Z^n,\\
0,&k\notin q_H\Z^n
\end{cases}
\]
shows that the averaging removes all noninteger frequencies.
Hence $Q_H$ has integer frequencies.
By \eqref{hd:detect-integer}, all its factors at $x=0$
are nonzero. Moreover, since $0\in F_{q_H}$, we have
\begin{equation}\label{hd:finite-levels}
Q_H(0)\ne0,\qquad
P(A^{-\ell}x)=0\text{ for some }1\le\ell\le H
\ \Longrightarrow\ Q_H(x)=0.
\end{equation}

For $\gamma\in\Lambda$, define the tail function
\[
R_{\gamma,H}(\omega)
=\prod_{\ell>H}u_{\gamma,\ell}(\omega_\ell)
=e\left(\left\langle\gamma,
\sum_{\ell>H}M^{-\ell}\omega_\ell\right\rangle\right).
\]
Since $D$ is finite and $\sum_{\ell\ge1}\|M^{-\ell}\|<\infty$,
the inequality $|1-e(t)|\le2\pi|t|$ gives
\[
\|1-R_{\gamma,H}\|_\infty
\le2\pi\|\gamma\|\max_{d\in D}\|d\|
\sum_{\ell>H}\|M^{-\ell}\|\longrightarrow0
\qquad(H\to\infty).
\]
Here $\|\cdot\|_\infty$ denotes the supremum norm on $\Omega$.
Since $L^2(\mu)$ is separable, we may enumerate
$\Lambda=\{\gamma_i\}$ using positive integer indices
(a finite list if $\Lambda$ is finite).
Given $\varepsilon>0$, choose an integer $H_i\ge1$ for each $\gamma_i$
so large that
\begin{equation}\label{hd:budget}
\|1-R_{\gamma_i,H_i}\|_\infty^2<2^{-i}\varepsilon.
\end{equation}
Put $P_{\gamma_i}(x)=Q_{H_i}(x-\gamma_i)$, which is again a trigonometric polynomial with integer frequencies.
By \eqref{hd:finite-levels}, we have
$P_{\gamma_i}(\gamma_i)=Q_{H_i}(0)\ne0$.
Applying Lemma~\ref{hd:selection}, we obtain a finite
set $\Gamma\subset\Lambda$ and arbitrarily large levels
$h$ at which \eqref{hd:cover} holds for all $\lambda\in\Lambda$.
Take such an $h>\max_{\gamma_i\in\Gamma}H_i$.

Write $R_i=R_{\gamma_i,H_i}$.
For each $\gamma_i\in\Gamma$, put
$
C_i=\{\lambda\in\Lambda:P_{\gamma_i}(\lambda)\ne0,\ 
\langle u_{\lambda,h},u_{\gamma_i,h}\rangle_D\ne0\}.
$
By \eqref{hd:cover}, the sets $C_i$ cover $\Lambda$.
We claim that
\[
\langle\psi_hR_i,F_\lambda\rangle=0
\qquad(\lambda\in C_i).
\]
If $\lambda\ne\gamma_i$, then by \eqref{hd:detect},
$P(A^{-\ell}(\lambda-\gamma_i))=0$ for some $\ell\ge1$,
and hence $m_D(A^{-\ell}(\lambda-\gamma_i))=0$.
Since $P_{\gamma_i}(\lambda)\ne0$, \eqref{hd:finite-levels}
gives $\ell>H_i$.
Since $\langle u_{\lambda,h},u_{\gamma_i,h}\rangle_D\ne0$,
\eqref{hd:rowinner} gives $\ell\ne h$. As $\ell>H_i$ and $\ell\ne h$, the factor depending on $\omega_\ell$ in the integrand of $\langle\psi_hR_i,F_\lambda\rangle$ is $u_{\gamma_i,\ell}(\omega_\ell)\overline{u_{\lambda,\ell}(\omega_\ell)}$.
Averaging first over $\omega_\ell$ in
$\langle\psi_hR_i,F_\lambda\rangle$ therefore gives
the zero factor
$\langle u_{\gamma_i,\ell},u_{\lambda,\ell}\rangle_D=0$.
If $\lambda=\gamma_i$, then $|R_i|=1$ and \eqref{hd:rows}
give
\[
\langle\psi_hR_i,F_{\gamma_i}\rangle
=\left\langle\psi_h,
\prod_{\ell=1}^{H_i}u_{\gamma_i,\ell}(\omega_\ell)
\right\rangle=0.
\]
Indeed, the product depends only on the first $H_i$ digits,
whereas $\psi_h=g(\omega_h)$ has mean zero and is independent of that product, since $h>H_i$.
This proves the claim.

Since $\|\psi_h\|=1$, Bessel's inequality and
\eqref{hd:budget} yield
\begin{equation}\label{hd:tail}
\begin{aligned}
\sum_{\lambda\in C_i}|\langle\psi_h,F_\lambda\rangle|^2
=\sum_{\lambda\in C_i}
|\langle\psi_h(1-R_i),F_\lambda\rangle|^2
\le\|\psi_h(1-R_i)\|^2
\le\|1-R_i\|_\infty^2<2^{-i}\varepsilon.
\end{aligned}
\end{equation}
Since the sets $C_i$ cover $\Lambda$, summing
\eqref{hd:tail} gives
\[
\begin{aligned}
\sum_{\lambda\in\Lambda}|\langle\psi_h,F_\lambda\rangle|^2
\le\sum_{\gamma_i\in\Gamma}
\sum_{\lambda\in C_i}|\langle\psi_h,F_\lambda\rangle|^2
\le\sum_{\gamma_i\in\Gamma}2^{-i}\varepsilon
\le\varepsilon.
\end{aligned}
\]
Since there are arbitrarily large such $h$ and
$\varepsilon>0$ is arbitrary, this proves \eqref{hd:liminf}.	
\end{proof}

\subsection{Proof of the integer-zero theorem}
	
\begin{proof}[Proof of Theorem~\ref{hd:main}]
\emph{\textup{(i)}.}
Assume that $\widehat\mu(k)\ne0$ for every $k\in\Z^n$,
and let $E(\Lambda)$ be orthogonal in $L^2(\mu)$. Choose distinct $a,b\in D$. Since $M$ is expanding,
$M^{-t}(a-b)\ne0$ for every $t\ge1$ and
$M^{-t}(a-b)\to0$ as $t\to\infty$.
Choose $t\ge1$ such that
$0<\|M^{-t}(a-b)\|_\infty<1$, and let $k_0\in\Z^n$
be a standard basis vector corresponding to a nonzero
coordinate of $M^{-t}(a-b)$. Then
$
0<|\langle a-b,A^{-t}k_0\rangle|
=|\langle M^{-t}(a-b),k_0\rangle|<1
$,
so $u_{k_0,t}(a)\ne u_{k_0,t}(b)$. Put
\[
g(d)=\sqrt{\frac N2}
\bigl(\mathbf1_{\{a\}}(d)-\mathbf1_{\{b\}}(d)\bigr),
\qquad \psi_h(\omega)=g(\omega_h).
\]
Clearly, $N^{-1}\sum_{d\in D}g(d)=0$ and $\|g\|_D=1$.
Moreover,
\[
\delta:=|\langle g,u_{k_0,t}\rangle_D|
=\frac{|u_{k_0,t}(a)-u_{k_0,t}(b)|}{\sqrt{2N}}>0.
\]
Since the digits are independent and uniformly distributed
on $D$, we have
\[
\|\psi_h\|^2=\|g\|_D^2=1,\qquad
\langle\psi_h,\psi_j\rangle
=\left|\frac1N\sum_{d\in D}g(d)\right|^2=0
\quad(h\ne j).
\]
Thus $(\psi_h)$ is an orthonormal sequence in
$L^2(\Omega,\mathbb P)$.

For $h\ge t$, consider the unit vector
$F_{A^{h-t}k_0}\in\mathcal H$.
Since $A^{h-t-j}k_0\in\Z^n$ for $1\le j\le h-t$,
the first $h-t$ factors in \eqref{hd:rows} for $\lambda=A^{h-t}k_0$ are identically one.
Hence
\[
F_{A^{h-t}k_0}(\omega)
=\prod_{j\ge1}u_{k_0,j}(\omega_{h-t+j}).
\]
The factor with $j=t$ depends on $\omega_h$.
By independence of the digits and bounded convergence,
we obtain
\begin{align*}
|\langle\psi_h,F_{A^{h-t}k_0}\rangle|
=\delta\prod_{\substack{j\ge1\\j\ne t}}
|m_D(A^{-j}k_0)|
\ge\delta|\widehat\mu(k_0)|=:c>0,
\end{align*}
where the inequality follows from \eqref{pre:product}
and $|m_D|\le1$. Note that $c$ is independent of $h$.

Let $\mathcal L=\overline{\operatorname{span}}
\{F_\lambda:\lambda\in\Lambda\}$ and
$\mathcal K=\mathcal H\ominus\mathcal L$.
For a closed subspace $\mathcal V$ of $L^2(\Omega,\mathbb P)$,
write $P_{\mathcal V}$ for the orthogonal projection onto
$\mathcal V$.
Since $F_{A^{h-t}k_0}$ is a unit vector in $\mathcal H$,
the Cauchy--Schwarz inequality gives
\[
c\le|\langle\psi_h,F_{A^{h-t}k_0}\rangle|
=|\langle P_{\mathcal H}\psi_h,F_{A^{h-t}k_0}\rangle|
\le\|P_{\mathcal H}\psi_h\|.
\]
Using the orthogonal decomposition
$\mathcal H=\mathcal L\oplus\mathcal K$, we obtain
\[
c^2\le\|P_{\mathcal H}\psi_h\|^2
=\|P_{\mathcal L}\psi_h\|^2+\|P_{\mathcal K}\psi_h\|^2
\qquad(h\ge t).
\]
By \eqref{pre:layers} and orthogonality, $P=m_D$
satisfies \eqref{hd:detect}. The absence of integer
Fourier zeros and \eqref{pre:product} give
\eqref{hd:detect-integer}.
Applying Lemma~\ref{hd:weights} with $P=m_D$,
we obtain \eqref{hd:liminf}.
Consequently, there are infinitely many $h\ge t$
for which
\[
\|P_{\mathcal L}\psi_h\|^2
=\sum_{\lambda\in\Lambda}|\langle\psi_h,F_\lambda\rangle|^2
<c^2/2.
\]
For each such $h$, we have
$\|P_{\mathcal K}\psi_h\|^2\ge c^2/2$.

Suppose that $\mathcal K$ is finite-dimensional, with
orthonormal basis $v_1,\ldots,v_s$.
Bessel's inequality for the orthonormal sequence
$(\psi_h)$ gives
\[
\begin{aligned}
\sum_{h\ge1}\|P_{\mathcal K}\psi_h\|^2
=\sum_{i=1}^s\sum_{h\ge1}
|\langle\psi_h,v_i\rangle|^2
\le\sum_{i=1}^s\|v_i\|^2=s,
\end{aligned}
\]
contrary to the lower bound for infinitely many $h$.
Thus $\dim\mathcal K=\infty$, and the isometry $U$
gives \eqref{hd:codim}.
Since a spectrum has zero orthogonal complement, spectrality of $\mu$ implies that
$\widehat\mu(k)=0$ for some $k\in\Z^n\setminus\{0\}$,
as $\widehat\mu(0)=1$.

\smallskip
\emph{\textup{(ii)}.}
If $N\notin W(m)$, Lemma~\ref{pre:zeros} gives
$\widehat\mu(k)\ne0$ for every $k\in\Z^n$.
Thus \eqref{hd:codim} holds for every such family by
part~\textup{(i)}, and hence $\mu$ is non-spectral.
\end{proof}

\section{Finite orthogonality and the two non-spectral classes}\label{sec:conjecture}

\subsection{A criterion for finite orthogonality}
In this section, we prove Theorem~\ref{fin:equiv},
disprove the strong conjecture, and illustrate the
distinction between the two non-spectral classes.

\begin{proof}[Proof of Theorem~\ref{fin:equiv}]
\emph{\textup{(iii)} implies \textup{(ii)}.}
Suppose that $\widehat\mu_{M,D}(k)\ne0$ for every $k\in\Z^n$.
If $Z_D^n=\varnothing$, then \eqref{pre:layers} gives
$\mathcal Z(\widehat\mu_{M,D})=\varnothing$, so we may take $K=1$.
Assume henceforth that $Z_D^n\ne\varnothing$.
By Lemma~\ref{pre:mask-dimension}(iii), there is a nonempty finite set
$F\subset V$, with $V$ as in \eqref{def:V-r}, satisfying \eqref{pre:finite-representatives}.
Choose a real basis $v_1,\ldots,v_r$ of $V$ consisting of integer
vectors and put $Q=(v_1,\ldots,v_r)$. By the definition of $V$ (see \eqref{def:V-r}), $MV\subset V$,
and since $M$ is invertible, $MV=V$. Thus $AV^\perp=V^\perp$,
where $A=M^*$. Indeed, for $w\in V^\perp$
and $v\in V$, $\langle Aw,v\rangle=\langle w,Mv\rangle=0$;
the equality follows by invertibility of $A$.
Since $A^jV^\perp=V^\perp$ for every $j\ge1$,
it follows from \eqref{pre:layers} and
\eqref{pre:finite-representatives} that
\[
\mathcal Z(\widehat\mu_{M,D})
=\bigcup_{j\ge1}A^j(F+\Z^n+V^\perp)
=\bigcup_{j\ge1}(A^jF+A^j\Z^n+V^\perp).
\]
Since $A^j\Z^n\subset\Z^n$ and
$V^\perp+V^\perp=V^\perp$, we obtain
\begin{equation}\label{fin:fourier-representatives}
\begin{split}
\mathcal Z(\widehat\mu_{M,D})
\subset\bigcup_{j\ge1}(A^jF+\Z^n+V^\perp)\quad{\text{and}}\quad
\mathcal Z(\widehat\mu_{M,D})+V^\perp
=\mathcal Z(\widehat\mu_{M,D}).
\end{split}
\end{equation}

Let $E(\Lambda)$ be a nonempty orthogonal exponential family in $L^2(\mu_{M,D})$.
Without loss of generality, assume $0\in\Lambda$.
Since $F$ is finite, the rational span of $1$ and all coordinates of the points of $F$ has a finite basis containing $1$. Thus we can choose real numbers
$1,\theta_1,\ldots,\theta_s$ which are linearly independent over $\Q$
and a positive integer $q$ such that every $u\in F$ can be written as
\[
 u=\frac1q\left(a_0(u)+\sum_{\ell=1}^s\theta_\ell a_\ell(u)\right),
 \qquad a_\ell(u)\in\Z^n\quad(0\le\ell\le s).
\]
Here we allow $s=0$. By \eqref{pre:orth} and
\eqref{fin:fourier-representatives}, and since $A$ is an integer matrix,
we may fix for each $\lambda\in\Lambda$ a representation
\begin{equation}\label{fin:frequency-representation}
 \lambda=\frac1q\left(b_0(\lambda)+\sum_{\ell=1}^s
 \theta_\ell b_\ell(\lambda)\right)+w_\lambda,
 \quad b_\ell(\lambda)\in\Z^n,\quad w_\lambda\in V^\perp.
\end{equation}
For $\lambda=0$, take all these vectors to be zero.

Choose a prime $p$ such that $p\nmid m$ and
$\|Q^*a_\ell(u)\|_\infty<p$ for all $u\in F$, $1\le\ell\le s$.
Such a prime exists since $F$ is finite.
For each $\lambda\in\Lambda$, consider the residue classes
of $b_0(\lambda)$ modulo $q\Z^n$ and of $b_\ell(\lambda)$
modulo $p\Z^n$, $1\le\ell\le s$. There are at most
$q^np^{ns}$ possible choices of these residue classes.
Suppose that $\#\Lambda>q^np^{ns}$. By the pigeonhole principle,
there exist distinct $\lambda,\gamma\in\Lambda$ such that $\Delta b_0\in q\Z^n$ and $\Delta b_\ell\in p\Z^n$,
where $\Delta b_\ell=b_\ell(\lambda)-b_\ell(\gamma)$ for {$0\le\ell\le s$}.
By orthogonality and \eqref{fin:fourier-representatives},
there exist $j\ge1$, $u\in F$, $z\in\Z^n$ and $w\in V^\perp$
such that
$
\lambda-\gamma=A^ju+z+w.
$
Since the columns of $Q$ form a basis of $V$, we have
$\ker Q^*=V^\perp$. Applying $Q^*$ to both sides of the
above equality and using \eqref{fin:frequency-representation}
and the representation of $u$, we obtain
\[
Q^*\left(\Delta b_0+\sum_{\ell=1}^s
\theta_\ell\Delta b_\ell\right)
=
Q^*\left(A^ja_0(u)+\sum_{\ell=1}^s
\theta_\ell A^ja_\ell(u)+qz\right).
\]
Since $Q$, $A$, $\Delta b_\ell$, $a_\ell(u)$ and $z$
have integer entries, and $1,\theta_1,\ldots,\theta_s$
are linearly independent over $\Q$, comparison of the
coefficients of $\theta_\ell$ gives
$
Q^*(\Delta b_\ell-A^ja_\ell(u))=0,$ 
$
1\le\ell\le s.
$
Equivalently,
$\Delta b_\ell-A^ja_\ell(u)\in V^\perp$.
Since $A^{-j}V^\perp=V^\perp$, it follows that
$
A^{-j}\Delta b_\ell-a_\ell(u)\in V^\perp.
$
Applying $Q^*$ and multiplying by $m^j$, we obtain
$
m^jQ^*a_\ell(u)
=Q^*(m^jA^{-j})\Delta b_\ell.
$
By the adjugate formula,
$m^jA^{-j}=(mA^{-1})^j\in M_n(\Z)$.
Together with $\Delta b_\ell\in p\Z^n$, this gives
\[
m^jQ^*a_\ell(u)\equiv0\pmod p.
\]
Since $p\nmid m$, we have $Q^*a_\ell(u)\equiv0\pmod p$.
By the choice of $p$, namely
$\|Q^*a_\ell(u)\|_\infty<p$, we must have
$Q^*a_\ell(u)=0$. Hence $a_\ell(u)\in V^\perp$.
Since $A^jV^\perp=V^\perp$ and
$\Delta b_\ell-A^ja_\ell(u)\in V^\perp$, we obtain
$\Delta b_\ell\in V^\perp$ for every $1\le\ell\le s$.

Returning to \eqref{fin:frequency-representation}, we get
\[
\lambda-\gamma\in\frac{\Delta b_0}{q}+V^\perp
\subset\Z^n+V^\perp.
\]
Thus $\lambda-\gamma=k+v$ for some $k\in\Z^n$ and
$v\in V^\perp$. Since $\lambda-\gamma$ is a Fourier zero,
the second equality in \eqref{fin:fourier-representatives}
gives
$
k=(\lambda-\gamma)-v\in\mathcal Z(\widehat\mu_{M,D}),
$
contrary to \textup{(iii)}. Thus
$
\#\Lambda\le q^np^{ns}=:K(M,D).
$
The choices of $q,p,s$ depend only on $M,D$, not on $\Lambda$.

\emph{\textup{(ii)} implies \textup{(i)}.}
A common finite upper bound on the cardinalities excludes an
infinite orthogonal set.

\emph{\textup{(i)} implies \textup{(iii)}.}
This follows immediately from Proposition~\ref{pre:integer-orbit}.
Finally, if $N\notin W(m)$, Theorem~\ref{hd:main}\textup{(ii)}
gives \textup{(iii)} and the non-spectrality of $\mu_{M,D}$.
The implication \textup{(iii)}$\Rightarrow$\textup{(ii)}
yields the uniform bound. Thus $\mu_{M,D}$ belongs to
class~\textup{(I)}.
\end{proof}

\begin{remark}[A finite mask zero set with irrational points]\label{re:irrational}
Let
\[
D=\{(0,0)^t,(1,0)^t,(0,1)^t,(1,2)^t,(-1,-2)^t\},
\qquad M=2I_2.
\]
It follows from \cite[Remark~3.1]{WangLiu} that
$\#Z_D^2<\infty$ but $Z_D^2\not\subset\Q^2$.
Since $5\notin W(4)$, Theorem~\ref{fin:equiv}
implies that every orthogonal exponential family in $L^2(\mu_{M,D})$ is finite, with a uniform bound on its cardinality.
Thus Theorem~\ref{fin:equiv} applies to cases
not covered by \cite[Theorem~1.2]{WangLiu}.	
\end{remark}

\begin{example}\label{fin:effective-example}
Let $M=2I_3$ and $D=\{\mathbf0,\mathbf e_1,\mathbf e_2\}$.
Here $r=2$, $3\notin W(8)$, and
\[
 Z_D^3=\{(1/3,2/3),(2/3,1/3)\}\times[0,1).
\]
Thus $Z_D^3$ is infinite, but $\dim_H Z_D^3=1<3-2+1$.
Theorem~\ref{fin:equiv} shows that $\mu_{M,D}$ is of
class~\textup{(I)}, with a uniform bound on the cardinalities
of its orthogonal exponential families.
\end{example}

\subsection{An infinite orthogonal set under the cardinality obstruction}

We construct a planar non-spectral measure with $N\notin W(m)$
that admits a countably infinite orthogonal exponential family.
This disproves the class~\textup{(I)} assertion in Li's
non-spectral conjecture and shows that the dimension assumption
in Theorem~\ref{fin:equiv} cannot be omitted: the effective dimension
is $r=2$ and $\dim_H Z_D^2=1$.

\begin{theorem}\label{fin:jordan}
Let
$M=\begin{pmatrix}3&1\\0&3\end{pmatrix}$ and $D=\{\mathbf0,\mathbf e_2\}$, where $\mathbf0=(0,0)^t$ and $\mathbf e_2=(0,1)^t$.
Then $\#D=2\notin W(9)$, but there exists a countably
infinite set $\Lambda\subset\Q^2$ such that $E(\Lambda)$
is orthogonal in $L^2(\mu_{M,D})$.
Moreover, $\mu_{M,D}$ is non-spectral and hence
belongs to class~\textup{(II)}.	
\end{theorem}

\begin{proof}
Put $A=M^*$. For $j\ge1$ and $(x,y)^t\in\R^2$, we have
$
A^{-j}(3x,y)^t=3^{-j}(3x,y-jx)^t.
$
Since
$
m_D(t_1,t_2)=\frac{1+e^{2\pi it_2}}2$, we have 
$
Z_D^2=[0,1)\times\{1/2\}.
$
The vectors $\mathbf e_2$ and $M\mathbf e_2$ are linearly independent, so $r=2$.
It follows from \eqref{pre:layers} that
\begin{equation}\label{fin:phase}
(3x,y)^t\in\mathcal Z(\widehat\mu_{M,D})
\quad\Longleftrightarrow\quad
\frac{y-jx}{3^j}\in\Z+\frac12
\quad\text{for some }j\ge1.
\end{equation}

We shall construct
\[
\Lambda=\{\lambda_k=(3x_k,y_k)^t:k\ge0\},
\qquad x_k=(3/2)^k-1,\quad y_k\in3^k\Z,
\]
with $y_0=0$, such that $E(\Lambda)$ is orthogonal.
By \eqref{fin:phase} and \eqref{pre:orth}, it suffices
to choose $y_k$ inductively so that, for every $k>i\ge0$,
there exists an integer $j\ge1$ with
\begin{equation}\label{fin:pair}
\frac{y_k-y_i-j(x_k-x_i)}{3^j}\in\Z+\frac12.
\end{equation}

Fix $k\ge1$ and suppose that $y_0,\ldots,y_{k-1}$
have been chosen with this property.
Starting with the temporary value $y_k=0$ and
$j_{-1}=k$, we construct $y_k$ in $k$ steps.
The integers $j_i$ below are chosen for this fixed $k$.
At step $i$ $(0\le i<k)$, we choose an integer
$j_i>j_{i-1}$ and replace the current value of $y_k$
by an element of $3^k\Z$ satisfying
\[
\frac{y_k-y_\ell-j_\ell(x_k-x_\ell)}{3^{j_\ell}}
\in\Z+\frac12
\qquad(0\le\ell\le i).
\]
At each step, the previously chosen integers
$j_0,\ldots,j_{i-1}$ and $y_0,\ldots,y_{k-1}$
remain unchanged.

To this end, using the current value of $y_k$,
choose an integer $j_i>j_{i-1}$ satisfying
\begin{equation}\label{fin:congruence}
2^k(x_k-x_i)j_i
\equiv 2^k(y_k-y_i)-2^{k-1}3^{j_{i-1}}
\pmod{2^k3^{j_{i-1}}}.
\end{equation}
To see that such a choice is possible, note that
$
2^k(x_k-x_i)=3^i(3^{k-i}-2^{k-i}),
$
where $3^{k-i}-2^{k-i}$ is odd and is not
divisible by $3$.
Since $j_{i-1}\ge k>i$, we have
$
\gcd\bigl(2^k(x_k-x_i),2^k3^{j_{i-1}}\bigr)=3^i.
$
Also, $y_k\in3^k\Z$ and $y_i\in3^i\Z$, so
the right-hand side of \eqref{fin:congruence}
is divisible by $3^i$.
Hence \eqref{fin:congruence} is solvable, and its
integer solutions form a residue class modulo
$2^k3^{j_{i-1}-i}$.
We may therefore choose a solution $j_i>j_{i-1}$.

Dividing the congruence in \eqref{fin:congruence}
by $2^k$, we obtain
$
y_i+j_i(x_k-x_i)+\frac{3^{j_{i-1}}}{2}-y_k
\in3^{j_{i-1}}\Z.
$
Since $j_i>j_{i-1}$ and $3$ is odd, it follows that
$
\frac{3^{j_i}-3^{j_{i-1}}}{2}
=3^{j_{i-1}}\frac{3^{j_i-j_{i-1}}-1}{2}
\in3^{j_{i-1}}\Z.
$
Adding these two relations gives
\begin{equation}\label{fin:preserve}
y_i+j_i(x_k-x_i)+\frac{3^{j_i}}2-y_k
\in3^{j_{i-1}}\Z.
\end{equation}
We now replace $y_k$ by
$
y_i+j_i(x_k-x_i)+\frac{3^{j_i}}2.
$
By \eqref{fin:preserve} and $j_{i-1}\ge k$,
the new value of $y_k$ still belongs to $3^k\Z$.
Moreover, we have
$
\frac{y_k-y_i-j_i(x_k-x_i)}{3^{j_i}}=\frac12
$.
For each $\ell<i$, the change in $y_k$ is a
multiple of $3^{j_\ell}$, since $j_\ell\le j_{i-1}$.
Hence the conditions already established for
$\ell<i$ remain valid. After these $k$ steps, the resulting value of $y_k$
satisfies \eqref{fin:pair} for every $0\le i<k$.
This completes the inductive construction.

Since $x_k$ is strictly increasing and
$x_k,y_k\in\Q$, the set $\Lambda$ is a countably
infinite subset of $\Q^2$.
By \eqref{fin:phase}, \eqref{fin:pair} and the symmetry of the Fourier zero set, we have
$
(\Lambda-\Lambda)\setminus\{0\}
\subset\mathcal Z(\widehat\mu_{M,D}).
$
Therefore, \eqref{pre:orth} shows that $E(\Lambda)$
is orthogonal in $L^2(\mu_{M,D})$.
Finally, since $2\notin W(9)=3\Z_{\ge0}$,
Theorem~\ref{hd:main}\textup{(ii)} gives
non-spectrality. Hence $\mu_{M,D}$ belongs to
class~\textup{(II)}.	
\end{proof}

An infinite mask zero set does not, however, imply the existence
of an infinite orthogonal exponential family.
For the matrix $M$ in Theorem~\ref{fin:jordan}, the next example
gives two digit sets of equal cardinality, both with
$\dim_H Z_D^2=1$, whose measures belong to classes~\textup{(I)}
and \textup{(II)}, respectively.

\begin{example}\label{fin:same-matrix}
Let
\[
 M=\begin{pmatrix}3&1\\0&3\end{pmatrix},\qquad
 F=\{0,1,2,4\},\qquad
 D_1=\{0,1\}\times F,\qquad D_2=F\times\{0,1\}.
\]
Then $\#D_1=\#D_2=8\notin W(9)$. Both digit sets are
non-collinear, so $r=2$ for each of them.
Moreover,
\[
 Z_{D_1}^2=\{1/2\}\times[0,1),\qquad
 Z_{D_2}^2=[0,1)\times\{1/2\}.
\]
Although both zero sets have Hausdorff dimension one,
$\mu_{M,D_1}$ is of class~\textup{(I)}, with the maximum cardinality of an orthogonal exponential family equal to two, whereas $\mu_{M,D_2}$ is of
class~\textup{(II)}.
\end{example}

\begin{proof}
First, $1+z+z^2+z^4$ has no zero on $|z|=1$.
Indeed,
\[
 z^{-2}(1+z+z^2+z^4)=1+z^{-1}+z^2+z^{-2}.
\]
Since $z^2+z^{-2}$ is real, a zero would satisfy
$\operatorname{Im}z=0$, hence $z=1$ or $z=-1$.
The original polynomial takes the values $4$ and $2$ at these
two points. Thus $m_F$ has no real zero. The identities
\[
 m_{D_1}(x_1,x_2)=\frac{1+e^{2\pi ix_1}}2\,m_F(x_2),\qquad
 m_{D_2}(x_1,x_2)=m_F(x_1)\,\frac{1+e^{2\pi ix_2}}2
\]
give the stated mask zero sets.

Put $A=M^*$. The first coordinate of $A^jx$ is $3^jx_1$,
so \eqref{pre:layers} gives
\[
 \mathcal Z(\widehat\mu_{M,D_1})
 =\bigcup_{j\ge1}\bigl(3^j(\Z+1/2)\times\R\bigr)
 =\tfrac32(2\Z+1)\times\R.
\]
If the exponentials associated with three distinct frequencies $\lambda_0,\lambda_1,\lambda_2$
were pairwise orthogonal, we would have
$
(\lambda_i-\lambda_0)_1=\tfrac32 a_i,
$ for
$i=1,2$ and $a_1,a_2\in2\Z+1$.
Their difference satisfies
$(\lambda_1-\lambda_2)_1\in3\Z$, which is incompatible with
orthogonality. Thus every orthogonal family has at most two
elements. The set $\{\mathbf0,(3/2,0)^t\}$ attains this bound. Since $8\notin W(9)$, Theorem~\ref{hd:main}\textup{(ii)} gives non-spectrality for $D_1$ as well. This proves the assertion for $D_1$.

For $D_2$, the mask zero set is the same as for
$\{\mathbf0,\mathbf e_2\}$. By \eqref{pre:layers}, their Fourier zero sets
are also the same. Hence the exponential family associated with the countably infinite frequency set
constructed in Theorem~\ref{fin:jordan} is orthogonal in $L^2(\mu_{M,D_2})$ as well. Since $8\notin W(9)$,
Theorem~\ref{hd:main}\textup{(ii)} gives non-spectrality.
Therefore $\mu_{M,D_2}$ is of class~\textup{(II)}.
\end{proof}

Thus even for a fixed expanding matrix, the value
$\dim_H Z_D^2=1$ does not determine the non-spectral type.

\section{Coprimality and examples}\label{sec:coprimality}

\subsection{The two arithmetic conditions}

For all integers $N,m\ge2$,
\begin{equation*}
 N\notin W(m)\quad\Longrightarrow\quad\gcd(N,m)=1.
\end{equation*}
Indeed, a prime $p$ dividing both $N$ and $m$ would give
$N=(N/p)p\in W(m)$. The converse fails: $\gcd(5,6)=1$,
whereas $5=2+3\in W(6)$. 

For $N\in\{2,3,4,6\}$, every representation of $N$ as a sum of
primes contains a prime divisor of $N$. Hence $\gcd(N,m)=1$ implies
$N\notin W(m)$ for these four values of $N$. The only representations
of $5$ as a sum of primes, up to order, are $5$ and $2+3$.
Thus, for $2\le N\le6$,	
\begin{equation}\label{app:only-five}
\gcd(N,m)=1\ \text{and}\ N\in W(m)
\quad\Longleftrightarrow\quad
N=5,\quad 6\mid m,\quad 5\nmid m.
\end{equation}
Consequently, Theorem~\ref{hd:main}\textup{(ii)} proves
Theorem~\ref{intro:coprimality}{\textup{(i)}} except in the five-digit
case in \eqref{app:only-five}. We first establish a more general
divisibility criterion for five-digit measures.

\subsection{\texorpdfstring{Recovery of digits}{Recovery of digits}}

Only in the proof of the five-digit assertion do we need the isometry
$U$ to be onto the whole coding space. We use the following consequence of the theorem of Deng and
Chen \cite[Theorem~1.1(b)]{DengChen}.

\begin{lemma}\label{pre:coding}
If $\mu_{M,D}$ is spectral, the isometry $U:f\mapsto f\circ\pi$ is onto
$L^2(\Omega,\mathbb P)$.
\end{lemma}

\begin{proof}
Write $\mu=\mu_{M,D}$. By \cite[Theorem~1.1(b)]{DengChen}, there exists
a Borel set $K_0$ in the support of $\mu$ such that
\begin{equation}\label{pre:dc}
 \mu(K_0)=1,\qquad K_0=\bigcup_{d\in D}\phi_d(K_0),\qquad
 \mu(\phi_d(K_0)\cap\phi_{d'}(K_0))=0\quad(d\ne d').
\end{equation}
For $k\ge0$ put $X_k(\omega)=\sum_{j\ge1}M^{-j}\omega_{k+j}$.
Each $X_k$ has distribution $\mu$, $X_0=\pi$, and
\begin{equation}\label{pre:tailrecursion}
 X_k=\phi_{\omega_{k+1}}(X_{k+1}),\qquad X_{k+1}=MX_k-\omega_{k+1}.
\end{equation}
Let $B_0$ be the union of the intersections in \eqref{pre:dc} and set
$C_d=\phi_d(K_0)\setminus B_0$. These Borel sets are disjoint, and
with probability one, $X_k\in K_0\setminus B_0$ for every $k\ge0$.
On this event, since $X_{k+1}\in K_0$, the first identity in
\eqref{pre:tailrecursion} gives $X_k\in C_{\omega_{k+1}}$. Thus $\omega_{k+1}$ is the unique $d$ for which $X_k\in C_d$.
It is therefore a measurable function of $X_k$. The second identity
in \eqref{pre:tailrecursion} then recovers $X_{k+1}$ from $X_k$.
Inductively, all the digits are measurable functions of $\pi$ almost
everywhere. Thus the range of $U$ contains every cylinder indicator.
Their linear span is dense in $L^2(\Omega, \mathbb P)$; since the range of $U$
is closed, $U$ is onto.
\end{proof}

\subsection{\texorpdfstring{Squaring the five phase factors}{Squaring the phase factors}}

We first record a simple fact about five unit complex numbers.
Let $z_0=1$ and $|z_j|=1$ for $0\le j\le4$. Then the following equivalence holds, with the
sets on the right viewed as multisets:
\begin{equation}\label{eq:five-power-sums}
 \sum_{j=0}^4z_j=\sum_{j=0}^4z_j^2=0
 \quad\Longleftrightarrow\quad
 \{z_0,\ldots,z_4\}=\{1,\zeta,\zeta^2,\zeta^3,\zeta^4\},
 \qquad \zeta=e(1/5).
\end{equation}
Indeed, let $s_\ell$ be the $\ell$th elementary symmetric function
of $z_0,\ldots,z_4$. If the two power sums vanish, then
$s_1=\sum_{j=0}^4z_j=0$ and
$2s_2=s_1^2-\sum_{j=0}^4z_j^2=0$. Since $|z_j|=1$,
$s_{5-\ell}=s_5\overline{s_\ell}$, so $s_3=s_4=0$. Hence
$\prod_{j=0}^4(X-z_j)=X^5-s_5$. As $z_0=1$, we have $s_5=1$.
The converse follows by summing the fifth roots of unity and their squares.

The proof of the following lemma adapts the Fourier argument of
Matolcsi, Ruzsa and Weiner \cite[Proposition~2.1]{MRW}
for complex Hadamard matrices of order five to the setting of
product orthonormal bases. For a complex Hilbert space $H$, we identify
$\C^5\otimes H$ with the Hilbert direct sum $H^5$ by
\[
u\otimes h=(u_0h,\ldots,u_4h),
\qquad u=(u_0,\ldots,u_4)\in\C^5,\quad h\in H.
\]
In particular,
$
\langle u\otimes h,v\otimes g\rangle
=\langle u,v\rangle_{\C^5}\langle h,g\rangle_H.
$

\begin{lemma}\label{lem:flat-squaring}
Let $H$ be a complex Hilbert space and $\Lambda$ a countable set.
Suppose that $\{u_\lambda\otimes h_\lambda:\lambda\in\Lambda\}$
is an orthonormal basis of $\C^5\otimes H$,
where $\|h_\lambda\|=1$ and
$u_\lambda=\frac1{\sqrt5}(z_{\lambda,0},\ldots,z_{\lambda,4})$ with $|z_{\lambda,j}|=1$.
Then $\{v_\lambda\otimes h_\lambda:\lambda\in\Lambda\}$
is also an orthonormal basis of $\C^5\otimes H$, where
$
 v_\lambda=\frac1{\sqrt5}(z_{\lambda,0}^2,\ldots,z_{\lambda,4}^2).
$
\end{lemma}

\begin{proof}
Let $\varepsilon_0,\ldots,\varepsilon_4$ be the standard
coordinate vectors, also regarded as vectors in $\Z^5$.
Applying Parseval's identity to $\varepsilon_0\otimes f$ gives
$
\frac15\sum_{\lambda\in\Lambda}
|\langle f,h_\lambda\rangle|^2=\|f\|^2
$ for
$f\in H$.
Thus $J:H\to\ell^2(\Lambda)$, defined by
$(Jf)_\lambda=5^{-1/2}\langle f,h_\lambda\rangle$,
is an isometry. For $\alpha\in\Z^5$, write
$z_\lambda^\alpha=\prod_{j=0}^4z_{\lambda,j}^{\alpha_j}$
and let $D_\alpha$ be the diagonal operator on
$\ell^2(\Lambda)$ with entries $z_\lambda^\alpha$.
Put $T_\alpha=J^*D_\alpha J$. Then $T_0=I_H$,
where $I_H$ denotes the identity operator on $H$, and
\[
T_\alpha f=\frac15\sum_{\lambda\in\Lambda}
z_\lambda^\alpha\langle f,h_\lambda\rangle h_\lambda,
\]
where the series converges in norm.

For $s=\pm1$, put
$u_\lambda^{(s)}=5^{-1/2}(z_{\lambda,j}^{s})_{j=0}^4$.
Both families
$\{u_\lambda^{(s)}\otimes h_\lambda:\lambda\in\Lambda\}$
are orthonormal, since for distinct indices at least one
factor in the tensor-product inner product is zero, and
conjugating the first factor preserves this property.
Identifying $\C^5\otimes H$ with $H^5$, we have
\[
(T_{\alpha+s\varepsilon_j}f)_{j=0}^4
=\frac1{\sqrt5}\sum_{\lambda\in\Lambda}
z_\lambda^\alpha\langle f,h_\lambda\rangle
u_\lambda^{(s)}\otimes h_\lambda.
\]
By orthonormality and the above Parseval identity,
\[
\sum_{j=0}^4\|T_{\alpha+s\varepsilon_j}f\|^2
=\frac15\sum_{\lambda\in\Lambda}
|\langle f,h_\lambda\rangle|^2
=\|f\|^2
\qquad(s=\pm1).
\]

Fix a unit vector $f\in H$ (the assertion is trivial
if $H=\{0\}$).
Let $\mathfrak S_5$ be the permutation group on
$\{0,1,2,3,4\}$ and write
$\sigma\alpha=(\alpha_{\sigma(0)},\ldots,\alpha_{\sigma(4)})$.
Define
\[
G(\alpha)=\frac{1}{2\cdot5!}
\sum_{\sigma\in\mathfrak S_5}\sum_{s=\pm1}
\|T_{s\sigma\alpha}f\|^2.
\]
Then $G$ is nonnegative and invariant under coordinate
permutations and simultaneous change of sign.
Since $T_0=I_H$ and $\|f\|=1$, we have $G(0)=1$.
Since each permutation permutes the vectors $\varepsilon_j$, averaging the preceding identities for both signs $s=\pm1$ gives
$
\sum_{j=0}^4G(\alpha+\varepsilon_j)=1.
$
Taking $\alpha=(-1,0,0,0,0)$ and using the symmetries
of $G$, we obtain
$
1+4G(1,-1,0,0,0)=1,
$
so $G(1,-1,0,0,0)=0$. Put
\[
\begin{aligned}
a&=G(2,-2,0,0,0),& b&=G(2,-1,-1,0,0), &
c&=G(1,1,-1,-1,0),& d&=G(2,1,-1,-1,-1).
\end{aligned}
\]
Taking $\alpha=(1,-2,0,0,0)$, $(1,-1,-1,0,0)$ and $(1,1,-1,-1,-1)$, respectively, and using $G(1,-1,0,0,0)=0$, yields $a+3b=1$, $b+2c=1$ and $3c+2d=1$.
Eliminating $b$ and $c$ gives $a+4d=0$.
Since $a,d\ge0$, we have $a=0$.
Every term in the average defining $a$ is nonnegative,
so $T_{2(\varepsilon_i-\varepsilon_j)}f=0$ whenever
$i\ne j$. As $f$ was arbitrary, we obtain
$T_{2(\varepsilon_i-\varepsilon_j)}=0
$ $(i\ne j)$.

For $F=\sum_{i=0}^4\varepsilon_i\otimes f_i
\in\C^5\otimes H$, using this identity and $T_0=I_H$,
we have
\[
\begin{aligned}
\sum_{\lambda\in\Lambda}
|\langle F,v_\lambda\otimes h_\lambda\rangle|^2
=\sum_{i,j=0}^4
\langle T_{2(\varepsilon_j-\varepsilon_i)}f_i,f_j\rangle
=\sum_{i=0}^4\|f_i\|^2
=\|F\|^2.
\end{aligned}
\]
Thus the new family satisfies Parseval's identity.
Since all its vectors have norm one, applying this
identity to each member gives orthogonality, as the term corresponding to that member is already
one. The identity also gives completeness, since any vector orthogonal to the new family has norm
zero.
\end{proof}

\subsection{\texorpdfstring{{A divisibility criterion for five-digit measures}}{A divisibility criterion for five-digit measures}}

{\begin{proposition}\label{fin:digit-orbit-five}
Suppose that $N=5$. For $v\in(D-D)\setminus\{0\}$, put
\[
 V_v=\operatorname{span}_{\Q}\{M^jv:j\ge0\},
 \qquad c_v=\det(M|_{V_v}).
\]
Then $c_v$ is a nonzero integer dividing $\det M$.
If $5\nmid c_v$ for some such $v$, then $\mu_{M,D}$
is non-spectral.
\end{proposition}}

\begin{proof}
Fix for the moment any nonzero $v\in D-D$ and put $B=M|_{V_v}$.
Since $V_v$ is a rational $M$-invariant subspace and $B$ is invertible,
extending a basis of $V_v$ to a basis of $\Q^n$
gives a block triangular matrix for $M$.
The characteristic polynomials of $B$ and of the induced
map on $\Q^n/V_v$ are monic rational factors of the
characteristic polynomial of $M$.
By Gauss's lemma, both have integer coefficients.
Comparing their constant terms shows that
$c_v\in\Z\setminus\{0\}$ and $c_v\mid\det M$.
Since the constant term of the characteristic polynomial
of $B$ is $(-1)^{\dim_{\Q} V_v}c_v$, multiplying its
Cayley--Hamilton identity by $B^{-1}$ gives
$c_vB^{-1}=q(B)$ for some $q\in\Z[x]$.
Consequently,
\[
 c_v^jM^{-j}v=q(M)^jv\in\Z^n
 \qquad(j\ge1).
\]
Now choose $v\in(D-D)\setminus\{0\}$ with $5\nmid c_v$.
Translating $D$ only translates the measure and multiplies
its mask by a factor of modulus one.
Since digit differences are unchanged by translation,
we may assume $\mathbf0\in D$. We retain the notation of Section~2.3 for the translated digit set.
Put
$
 R(x)=|m_D(x)|^2+|m_D(2x)|^2.
$
By \eqref{eq:five-power-sums}, $R(x)=0$ if and only if
the five phases $e(\langle d,x\rangle)$, $d\in D$,
are precisely the fifth roots of unity.

We claim that
\[
 R(A^{-j}k)\ne0\qquad(k\in\Z^n,\ j\ge1).
\]
Indeed, if $R(A^{-j}k)=0$, then the five digit phases at
$A^{-j}k$ are precisely the fifth roots of unity.
Writing $v=d-d'$ with $d\ne d'$, we see that the ratio
$e(\langle v,A^{-j}k\rangle)$ of the two distinct digit
phases is a primitive fifth root of unity. But
$
 c_v^j\langle v,A^{-j}k\rangle
 =\langle c_v^jM^{-j}v,k\rangle\in\Z,
$
so its order divides $|c_v|^j$, contrary to $5\nmid c_v$.

Suppose, to the contrary, that $\Lambda$ is a spectrum of
$\mu=\mu_{M,D}$. By Lemma~\ref{pre:coding},
$\{F_\lambda:\lambda\in\Lambda\}$ is an orthonormal
basis of the whole coding space.

We next show that for every $\lambda\ne\gamma$ in $\Lambda$,
\begin{equation}\label{eq:five-difference}
 R(A^{-j}(\lambda-\gamma))=0
 \qquad\text{for some }j\ge1.
\end{equation}
Fix such a pair and put $\xi=\lambda-\gamma$. Let
$
 J=\{j\ge1:m_D(A^{-j}\xi)=0\}.
$
By \eqref{pre:orth} and \eqref{pre:layers}, $J$ is nonempty.
It is finite since $A^{-j}\xi\to0$ and $m_D(0)=1$.
If \eqref{eq:five-difference} fails for this pair, then
$m_D(2A^{-j}\xi)\ne0$ for every $j\in J$.
We shall square the phase factors at precisely these positions.

At an unmodified digit position $s$, separate this position from
all the others and identify the space of functions on $D$ with
$\C^5$ by dividing coordinate values by $\sqrt5$.
The current orthonormal basis is of the form
$\{u_\eta\otimes h_\eta:\eta\in\Lambda\}$, with $h_\eta$ in the Hilbert space of the remaining digits, where
$u_\eta(d)=\frac1{\sqrt5}e(\langle d,A^{-s}\eta\rangle)$ with $\|h_\eta\|=1$.
By Lemma~\ref{lem:flat-squaring}, replacing $u_\eta$ by
$v_\eta(d)=5^{-1/2}e(2\langle d,A^{-s}\eta\rangle)$
gives another orthonormal basis.
Since this replacement preserves the product structure and
leaves all other digit factors unchanged, we may apply the
lemma successively at all positions in $J$.
By independence of the digits and bounded convergence,
the modulus of the inner product of the two modified
basis vectors corresponding to $\lambda$ and $\gamma$ is
\[
\prod_{j\in J}|m_D(2A^{-j}\xi)|
\prod_{\substack{j\ge1\\j\notin J}}|m_D(A^{-j}\xi)|.
\]
The first product is nonzero by assumption.
All factors in the second product are nonzero, and
$
\sum_{j\ge1}|1-m_D(A^{-j}\xi)|<\infty
$
by the convergence argument in Lemma~\ref{pre:zeros}.
Hence the second product is also nonzero.
This contradicts orthogonality and proves
\eqref{eq:five-difference}.

The trigonometric polynomial $R$ has integer frequencies and
$\mathcal Z(R)\subset\mathcal Z(m_D)$.
By \eqref{eq:five-difference}, it satisfies
\eqref{hd:detect} with $P=R$.
The claim proved above also gives
\eqref{hd:detect-integer} for $P=R$.
Choose a mean-zero unit function $g$ on $D$ and put
$\psi_h(\omega)=g(\omega_h)$ as in Lemma~\ref{hd:weights}.
Applying that lemma with $P=R$ gives
$
 \liminf_{h\to\infty}\sum_{\lambda\in\Lambda}
 |\langle\psi_h,F_\lambda\rangle|^2=0.
$
On the other hand, Parseval's identity on the coding space gives
$\sum_{\lambda\in\Lambda}|\langle\psi_h,F_\lambda\rangle|^2
 =\|\psi_h\|^2=1$, $h\ge1$,
a contradiction. This completes the proof.
\end{proof}

\begin{proof}[Proof of Theorem~\ref{intro:coprimality}\textup{(i)}]
If $N\notin W(m)$, the assertion follows from
Theorem~\ref{hd:main}\textup{(ii)}.
Otherwise, \eqref{app:only-five} gives $N=5$ and $5\nmid m$.
For any nonzero $v\in D-D$, we have $c_v\mid\det M$
by the proof of Proposition~\ref{fin:digit-orbit-five}.
Hence $5\nmid c_v$, and the assertion follows from
that proposition.
\end{proof}

\begin{example}\label{app:five-integer-zero}
\begin{enumerate}[label=\textup{(\roman*)}]
\item Take $M=12$ and $D=\{0,1,4,7,8\}$. Then
$\gcd(5,12)=1$ and $5=2+3\in W(12)$, but
$\mu_{12,D}$ is non-spectral by Theorem~\ref{intro:coprimality}{\textup{(i)}}.
In fact, if $\zeta=e^{2\pi i/12}$, then
\[
 5m_D(1/12)=(1+\zeta^4+\zeta^8)+(\zeta+\zeta^7)=0,
 \qquad \widehat\mu_{12,D}(1)=0.
\]
Thus $N\notin W(m)$ is sufficient but not necessary for non-spectrality.
\item {Take
\[
 M=\begin{pmatrix}12&0\\0&5\end{pmatrix},\qquad
 D=\{(0,0)^t,(1,0)^t,(4,0)^t,(7,0)^t,(8,1)^t\}.
\]
Here $5\mid m=60$. However, for the digit difference
$v=(1,0)^t$, we have $Mv=12v$ and hence $c_v=12$.
Since $5\nmid c_v$, Proposition~\ref{fin:digit-orbit-five}
gives non-spectrality. The same sum as in part~\textup{(i)} gives
$m_D(1/12,0)=0$, and so $\widehat\mu_{M,D}(1,0)=0$.}
\end{enumerate}
By Proposition~\ref{pre:integer-orbit}, both measures belong to class~\textup{(II)}.
\end{example}

\subsection{A seven-digit spectral measure}

The bound $N\leq 6$ in Theorem~\ref{intro:coprimality}{\textup{(i)}} is sharp when
all dimensions and all integer digit sets are allowed.
Recall that a triple $(R,D,L)$, with $R$ an expanding
integer matrix, $D,L\subset\Z^n$ finite and
$\#D=\#L=N$, is called a Hadamard triple if
\[
 N^{-1/2}
 (e^{2\pi i\langle R^{-1}d,\ell\rangle})_{d\in D,\ell\in L}
\]
is unitary (see \cite{DHL}).

\begin{proof}[Proof of Theorem~\ref{intro:coprimality}{\textup{(ii)}}]
Take $M=6I_6$ and $D=\{\mathbf0,\mathbf e_1,\ldots,\mathbf e_6\}$
as in part~{\textup{(ii)}}. Then $N=7$, $m=6^6$ and $\gcd(N,m)=1$.
Let $T(x_1,\ldots,x_6)=(x_2,\ldots,x_6,x_1)$, and set
\[
 v=(4,3,1,5,1,3)^t,\qquad
 L=\{\mathbf0,v,Tv,\ldots,T^5v\},\qquad
\zeta=e^{2\pi i/6}.
\]
The six cyclic shifts of $v$ are distinct because the entry
$4$ occurs only once. Hence $\#L=7$. Consider
\[
 H=\frac1{\sqrt7}
       \bigl(\zeta^{\langle d,\ell\rangle}\bigr)_{d\in D,\,\ell\in L}.
\]
Each column has norm one. For distinct $\ell,\ell'\in L$, put
$u=\ell'-\ell=(u_1,\ldots,u_6)^t$. Then
\[
 7(H^*H)_{\ell,\ell'}
 =\sum_{d\in D}\zeta^{\langle d,u\rangle}
 =1+\sum_{j=1}^6\zeta^{u_j}.
\]
Cyclically permuting the coordinates of $u$ leaves this sum
unchanged, and replacing $u$ by $-u$ conjugates it. It therefore
suffices to consider $u=v$ and $u=v-T^jv$, $1\le j\le5$.
The seven exponents $0,u_1,\ldots,u_6$, reduced modulo $6$,
split into the following groups:
\[
 \begin{array}{c|ccc}
 u&\text{first group}&\text{second group}&\text{third group}\\ \hline
 v&(0,3)&(1,4)&(1,3,5)\\
 v-T^jv,\ j=1,3,5&(1,4)&(2,5)&(0,2,4)\\
 v-T^jv,\ j=2,4&(0,3)&(0,3)&(0,2,4).
 \end{array}
\]
For example, $v-Tv\equiv(1,2,2,4,4,5)^t\pmod6$.
Every pair in the table has difference $3$, and every triple
has successive differences $2$. Therefore the corresponding powers of $\zeta$ in each group sum to
zero,
because
$\zeta^a+\zeta^{a+3}=0$ and $\zeta^a+\zeta^{a+2}+\zeta^{a+4}=0$.
This proves $H^*H=I_7$.

Since $M^{-1}d=d/6$, the entries of $H$ are
$7^{-1/2}e^{2\pi i\langle M^{-1}d,\ell\rangle}$.
Thus $(M,D,L)$ is a Hadamard triple. {Although spectrality follows from
\cite[Theorem~1.3]{DHL}, we give a direct proof with an explicit spectrum.}

Write $\mu=\mu_{M,D}$ and retain the notation of the coding
space introduced in Section~2.3. Recall that
$U:f\mapsto f\circ\pi$ is an isometry from $L^2(\mu)$ into
$L^2(\Omega,\mathbb P)$ and $F_\lambda=Ue_\lambda$.
We show that a spectrum of $\mu$ is given by
\[
\Lambda_k=L+6L+\cdots+6^{k-1}L,\qquad
\Lambda=\bigcup_{k\ge1}\Lambda_k.
\]
Since $0\in L\subset\{0,1,\ldots,5\}^6$, uniqueness of
base-six expansions gives $\#\Lambda_k=7^k$ and
$\Lambda_k\subset\Lambda_{k+1}$.
For distinct $\lambda,\gamma\in\Lambda_k$, write
\[
 \lambda=\sum_{j=0}^{k-1}6^j\ell_j,\qquad
 \gamma=\sum_{j=0}^{k-1}6^j\ell'_j,
 \qquad \ell_j,\ell'_j\in L,
\]
and let $j_0$ be the least index for which $\ell_{j_0}\ne\ell'_{j_0}$. Then
$
 6^{-j_0-1}(\lambda-\gamma)
 \equiv(\ell_{j_0}-\ell'_{j_0})/6\pmod{\Z^6}.
$
The orthogonality of the corresponding columns of $H$
and the periodicity of $m_D$ give
$m_D(6^{-j_0-1}(\lambda-\gamma))=0$.
Thus by \eqref{pre:layers} and \eqref{pre:orth}, $\{F_\lambda:\lambda\in\Lambda\}$ is orthonormal.

Moreover, the truncated functions
\[
G_{\lambda,k}(\omega)
 =e\left(\left\langle\lambda,
 \sum_{j=1}^k6^{-j}\omega_j\right\rangle\right),
 \qquad \lambda\in\Lambda_k,
\]
are orthonormal by the same zero factor and form a basis
for the $7^k$-dimensional space of functions of the
first $k$ digits.

For $y\in\operatorname{supp}\mu$, each coordinate is
nonnegative and
$\sum_{i=1}^6y_i\le\sum_{j\ge1}6^{-j}=1/5$.
Hence for $t\in[0,1]^6$, we have
$0\le\langle t,y\rangle\le1/5$, and
\[
 |\widehat\mu(t)|
 \ge\operatorname{Re}\widehat\mu(t)
 =\int\cos(2\pi\langle t,y\rangle)\,d\mu(y)
 \ge\cos(2\pi/5)=:c>0.
\]
For a function $g$ depending only on the first $k$ digits
and $\lambda\in\Lambda_k$, independence of the remaining
digits gives
\[
 |\langle g,F_\lambda\rangle|
 =|\langle g,G_{\lambda,k}\rangle|\,
 |\widehat\mu(6^{-k}\lambda)|.
\]
Since $6^{-k}\Lambda_k\subset[0,1]^6$, the
finite-dimensional Parseval identity yields
\[
 \sum_{\lambda\in\Lambda}
 |\langle g,F_\lambda\rangle|^2
 \ge c^2\sum_{\lambda\in\Lambda_k}
 |\langle g,G_{\lambda,k}\rangle|^2
 =c^2\|g\|^2.
\]
The functions depending on finitely many digits are dense
in $L^2(\Omega,\mathbb P)$. By Bessel's inequality,
the coefficient map into $\ell^2(\Lambda)$ is bounded,
so this lower bound extends to the whole coding space.
It follows that $\{F_\lambda:\lambda\in\Lambda\}$
is an orthonormal basis of $L^2(\Omega,\mathbb P)$.
Since $F_\lambda=Ue_\lambda$ and $U$ is an isometry,
$\Lambda$ is a spectrum of $\mu$.
\end{proof}

The matrix $\sqrt7H$ is obtained from the matrix $P_7$ in
\cite[\S5.7.2, (96)]{TadejZyczkowski} by arranging both
its rows and columns in the order $(1,6,2,4,7,5,3)$. The proof above verifies all of its
orthogonality relations directly.

In this example,
\[
 7=2+2+3\in W(6^6),\qquad
 7m_D(v/6)=(1+\zeta^3)+(\zeta+\zeta^4)
                    +(\zeta+\zeta^3+\zeta^5)=0.
\]
Hence $\widehat\mu_{M,D}(v)=0$ for the nonzero integer vector $v$.
Thus coprimality alone neither excludes integer Fourier zeros
nor implies non-spectrality. Together with
Theorem~\ref{intro:coprimality}{\textup{(i)}}, this proves that seven is the
smallest digit cardinality for which a spectral integral self-affine
measure can satisfy $\gcd(N,m)=1$.

\subsection{The remaining distinction between the two classes}

Theorem~\ref{hd:main}\textup{(ii)} shows that $N\notin W(m)$
implies the absence of integer Fourier zeros and hence
non-spectrality. Under this arithmetic condition,
Theorem~\ref{fin:equiv} gives finite orthogonality and a uniform
bound whenever $\dim_H Z_D^n<n-r+1$.
When this dimension condition fails, Theorem~\ref{fin:jordan} and
Example~\ref{fin:same-matrix} show that both classes can occur.
The remaining question is to find conditions on $M$ and $D$
that distinguish these two classes.
The Hausdorff dimension of the mask zero set alone does not do so.

The examples in this section also clarify the relations
between non-spectrality, the existence of integer Fourier
zeros, and coprimality of $N$ and $m$.
Example~\ref{app:five-integer-zero}\textup{(i)}
shows that $N\notin W(m)$ is not necessary for non-spectrality.
Part~\textup{(ii)} of that example shows that, even when
$5\mid m$, a single digit difference can provide a
divisibility obstruction to spectrality.
The seven-digit spectral example shows the sharpness
of the coprimality criterion in Theorem~\ref{intro:coprimality}.

\end{document}